\documentclass[11pt,a4paper]{article}
\usepackage[T1]{fontenc}
\usepackage[utf8]{inputenc}
\usepackage[english]{babel}
\usepackage{lmodern,amsmath,amssymb,booktabs,tabularx,array}
\usepackage[protrusion=alltext-nott]{microtype}
\usepackage[a4paper,left=23mm,right=23mm,top=20mm,bottom=22mm]{geometry}
\usepackage{tikz,float,caption,flafter,placeins}
\usetikzlibrary{arrows.meta,positioning,calc,matrix,patterns,decorations.pathreplacing}
\definecolor{pine}{HTML}{155D55}
\definecolor{rust}{HTML}{9B421E}
\definecolor{slate}{HTML}{425664}
\tikzset{every picture/.style={font=\small,>=Stealth},
 process/.style={draw=pine,rounded corners=2pt,fill=pine!5,align=center,inner sep=5pt},
 optional/.style={process,draw=slate,fill=slate!5},
 arr/.style={->,semithick}, source/.style={circle,fill=pine,inner sep=2.7pt},
 target/.style={rectangle,fill=rust,inner sep=2.4pt}}
\newcommand{\roadmap}{\begin{tikzpicture}[x=1cm,y=1cm]
\node[optional] (co) at (0,0) {Coarse solve\\and lift};
\node[optional] (lo) at (3.75,0) {Cell solves\\and forest extraction};
\node[process] (pr) at (7.75,0) {Full pricing pass\\(blocks or grid)};
\node[process] (end) at (12.9,0) {Check feasibility,\\restore output, return\\plan and potentials};
\node[process] (pi) at (7.75,-2) {Pool phase:\\scan and pivot};
\node[optional,font=\footnotesize] (au) at (1.9,1.45) {Auction on eligible assignments};
\draw[arr,dashed] (au.south-|co.north)--(co.north); \draw[arr,dashed] (au.south-|lo.north)--(lo.north);
\draw[arr,dashed] (au.east)-|node[pos=.3,above,font=\scriptsize]{or a starting basis} (pr.north);
\draw[arr] (co)--(lo); \draw[arr] (lo)--(pr);
\draw[arr] (pr)--node[above,align=center,font=\scriptsize]{no eligible arc\\at the final\\threshold} (end);
\draw[arr] ([xshift=-6mm]pr.south)--node[left,font=\scriptsize]{eligible arcs} ([xshift=-6mm]pi.north);
\draw[arr] ([xshift=6mm]pi.north)--node[right,font=\scriptsize]{updated prices} ([xshift=6mm]pr.south);
\node[optional,align=center] (st) at (12.9,-2) {Simplex stops,\\stall flag set};
\draw[arr] (pi)--node[below=2pt,align=center,font=\scriptsize]{no pivot (except\\after a greedy or\\supplied start)} (st);
\end{tikzpicture}}
\newcommand{\hilbertpic}{\begin{tikzpicture}[x=.64cm,y=.64cm]
\foreach \x/\y/\col in {0/0/pine,0/2/rust,2/2/pine,2/0/rust}
 {\fill[\col!12] (\x-.48,\y-.48) rectangle (\x+1.48,\y+1.48);}
\draw[pine,thick] (0,0)--(1,0)--(1,1)--(0,1)--(0,2)--(0,3)--(1,3)--(1,2)--(2,2)--(2,3)--(3,3)--(3,2)--(3,1)--(2,1)--(2,0)--(3,0);
\foreach \x/\y/\i in {0/0/1,1/0/2,1/1/3,0/1/4,0/2/5,0/3/6,1/3/7,1/2/8,2/2/9,2/3/10,3/3/11,3/2/12,3/1/13,2/1/14,2/0/15,3/0/16}
{\node[circle,fill=white,inner sep=1pt,font=\scriptsize] at (\x,\y) {\i};}
\node[process] (seg) at (8.5,1.5) {Consecutive ranks\\e.g., sites 5--8};
\node[optional] (cent) at (15,2.7) {Centroid\\for a coarse site};
\node[optional] (box) at (15,.3) {Bounding box\\for pricing};
\draw[arr] (3.7,1.5)--(seg); \draw[arr] (seg.east)--(cent.west); \draw[arr] (seg.east)--(box.west);
\end{tikzpicture}}
\newcommand{\implicitpic}{\begin{tikzpicture}[x=.4cm,y=.4cm]
\fill[slate!9] (.5,-5.5) rectangle (16.5,-4.5);
\foreach \c in {5,...,12}{\fill[rust!14] (\c-.5,-5.5) rectangle (\c+.5,-4.5);}
\foreach \c in {1,...,4,13,14,15,16}{\fill[pattern=north east lines,pattern color=slate!70] (\c-.5,-5.5) rectangle (\c+.5,-4.5);}
\draw[gray!40,very thin,step=1,shift={(.5,-.5)}] (0,0) grid (16,-8);
\foreach \r/\a/\b in {1/1/2,2/2/4,3/4/6,4/6/8,5/8/10,6/10/12,7/12/14,8/14/16}
 {\foreach \c in {\a,...,\b}{\fill[pine] (\c-.4,-\r-.4) rectangle (\c+.4,-\r+.4);}}
\foreach \r/\c in {1/4,2/1,2/6,3/2,3/8,4/4,4/10,5/11,6/8,6/14,7/9,7/16,8/11}
 {\draw[rust,thick] (\c,-\r) circle (.26);}
\foreach \r/\c in {3/5,6/11}{\draw[white,line width=2.2pt] (\c,-\r) circle (.26); \draw[rust,thick] (\c,-\r) circle (.26);}
\node[rust,inner sep=0pt,font=\small] at (6,-5) {$\bigstar$};
\foreach \c in {.5,4.5,8.5,12.5,16.5}{\draw[slate,semithick] (\c,-8.5)--(\c,-.5);}
\draw[slate,semithick] (.5,-8.5) rectangle (16.5,-.5);
\foreach \k in {1,...,4}{\node[font=\scriptsize,above] at (4*\k-1.5,-.5) {block \k};}
\foreach \r in {1,...,8}{\node[font=\scriptsize,left] at (.5,-\r) {$x_{\r}$};}
\node[font=\scriptsize,below] at (8.5,-8.5) {targets $y_1,\dots,y_{16}$ in Hilbert order};
\begin{scope}[shift={(18.2,-.6)},every node/.style={anchor=west,font=\footnotesize,inner sep=1pt}]
\fill[pine] (0,-.4) rectangle (.8,.4); \node at (1.3,0) {basic arc of the spanning tree, with its flow};
\draw[rust,thick] (.4,-1.6) circle (.26); \node at (1.3,-1.6) {pool arc (at most 48 per source by default)};
\node[rust,font=\small] at (.02,-3.2) {$\bigstar$}; \node at (1.3,-3.2) {eligible arc found for $x_5$ by a full pass};
\fill[rust!14] (0,-5.2) rectangle (.8,-4.4); \node at (1.3,-4.8) {block inspected for $x_5$};
\fill[pattern=north east lines,pattern color=slate!70] (0,-6.8) rectangle (.8,-6); \node at (1.3,-6.4) {block skipped for $x_5$ by its box bound};
\draw[gray!40] (0,-8.4) rectangle (.8,-7.6); \node at (1.3,-8) {implicit arc, its cost computed when priced};
\end{scope}
\end{tikzpicture}}
\newcommand{\scanpic}{\begin{tikzpicture}[x=.56cm,y=.56cm]
\fill[pattern=north east lines,pattern color=slate!35] (16,0) rectangle (24,1);
\foreach \k/\key in {0/6,1/9,2/7,3/7,4/8,5/3,6/7,7/6,8/8,9/4,10/9,11/6,12/7,13/2,14/8,15/6,16/7,17/9,18/6,19/8,20/7,21/9,22/6,23/8}{
 \def\col{gray}\ifnum\k>4 \ifnum\key<6 \def\col{black}\fill[pine!22] (\k,0) rectangle (\k+1,1);\fi\fi
 \node[font=\scriptsize,text=\col] at (\k+.5,.5) {\key};}
\draw[gray!50,very thin,step=1] (0,0) grid (24,1);
\foreach \c in {0,8,16,24}{\draw[slate,semithick] (\c,-.15)--(\c,1.15);}
\draw[slate,semithick] (0,0)--(24,0) (0,1)--(24,1);
\foreach \c/\m in {0/3,8/2,16/6}{\node[font=\scriptsize,above] at (\c+4,1.1) {chunk, least key \m};}
\draw[arr,pine,thick] (5.5,-1.3)--(5.5,-.1);
\node[font=\scriptsize,below,align=center] at (5.5,-1.3) {scan};
\draw[slate,decorate,decoration={brace,mirror,amplitude=4pt}] (8.1,-.25)--(23.9,-.25) node[midway,below=4pt,font=\scriptsize] {chunks whose keys the helpers refresh};
\node[font=\scriptsize,anchor=west] at (24.3,.5) {$\Sigma=5$};
\end{tikzpicture}}
\newcommand{\pivotgraphpanel}[1]{%
\coordinate (x1) at (0,0); \coordinate (x2) at (0,-1.8); \coordinate (x3) at (0,-3.6);
\coordinate (y1) at (5,.5); \coordinate (y2) at (5,-1.1); \coordinate (y3) at (5,-2.6); \coordinate (y4) at (5,-4.1);
\ifnum#1=1 \fill[rust!8,rounded corners=4pt] (-1.95,-1.35) rectangle (6.55,-4.5);\fi
\foreach \i in {1,2,3}{\foreach \j in {1,...,4}{\draw[gray!30,thin] (x\i)--(y\j);}}
\tikzset{fl/.style={fill=white,inner sep=.7pt,font=\scriptsize,text=pine},sg/.style={fill=white,inner sep=.4pt,font=\scriptsize,text=rust}}
\ifnum#1=0
 \draw[pine,very thick] (x1)--(y1) node[fl,pos=.3] {1.5} node[sg,pos=.62] {$-$};
 \draw[pine,very thick] (x1)--(y2) node[fl,pos=.25] {0.5} node[sg,pos=.72] {$+$};
 \draw[pine,very thick] (x2)--(y2) node[fl,pos=.25] {0.5} node[sg,pos=.86] {$-$};
 \draw[pine,very thick] (x2)--(y3) node[fl,pos=.5] {0.5};
 \draw[pine,very thick] (x3)--(y3) node[fl,pos=.5] {0.5};
 \draw[pine,very thick] (x3)--(y4) node[fl,pos=.5] {0.5};
 \draw[rust,very thick,dashed] (x2)--(y1) node[sg,pos=.62] {$+$};
 \draw[rust,thick] ($(x2)!.66!(y2)+(-.14,-.14)$)--++(.28,.28) ($(x2)!.66!(y2)+(-.14,.14)$)--++(.28,-.28);
\else
 \draw[pine,very thick] (x1)--(y1) node[fl,pos=.3] {1};
 \draw[pine,very thick] (x1)--(y2) node[fl,pos=.25] {1};
 \draw[pine,very thick] (x2)--(y1) node[fl,pos=.42] {0.5};
 \draw[pine,very thick] (x2)--(y3) node[fl,pos=.5] {0.5};
 \draw[pine,very thick] (x3)--(y3) node[fl,pos=.5] {0.5};
 \draw[pine,very thick] (x3)--(y4) node[fl,pos=.5] {0.5};
\fi
\foreach \i/\f/\g in {1/0/0,2/2/0,3/1/-1}{
 \node[circle,draw=slate,fill=white,inner sep=1.2pt,font=\scriptsize] at (x\i) {$x_{\i}$};
 \node[font=\scriptsize,anchor=east] at ($(x\i)+(-.3,0)$) {\ifnum#1=0 $f_{\i}=\f$\else\ifnum\i>1 \textcolor{rust}{$f_{\i}=\g$}\else$f_{\i}=\g$\fi\fi};}
\foreach \j/\f/\g in {1/1/1,2/2/2,3/1/3,4/1/3}{
 \node[rectangle,draw=slate,fill=white,inner sep=1.8pt,font=\scriptsize] at (y\j) {$y_{\j}$};
 \node[font=\scriptsize,anchor=west] at ($(y\j)+(.3,0)$) {\ifnum#1=0 $g_{\j}=\f$\else\ifnum\j>2 \textcolor{rust}{$g_{\j}=\g$}\else$g_{\j}=\g$\fi\fi};}
}
\newcommand{\pivotgraphpic}{\begin{tikzpicture}[x=.8cm,y=.8cm]
\begin{scope}\pivotgraphpanel{0}\node[font=\footnotesize] at (2.5,1.3) {before the pivot: cost 8};
 \node[font=\scriptsize,text=rust,anchor=north] at (2.5,-4.45) {entering arc $(x_2,y_1)$: $c_{21}=1$, $r_{21}=1-2-1=-2$};\end{scope}
\begin{scope}[xshift=8.9cm]\pivotgraphpanel{1}\node[font=\footnotesize] at (2.5,1.3) {after the pivot: cost $8-2\theta=7$};
 \node[font=\scriptsize,text=rust,anchor=north] at (2.5,-4.45) {shaded subtree: $f$ lowered and $g$ raised by 2};\end{scope}
\draw[arr,thick,slate] (6.85,-1.8)--(8.1,-1.8) node[midway,above,font=\scriptsize] {$\theta=0.5$};
\end{tikzpicture}}
\newcommand{\pivotpic}{\begin{tikzpicture}[x=1cm,y=1cm]
\foreach \x/\y/\id/\val/\sgn in {0/1/a/{0\to1}/+,2.7/1/b/{2\to1}/-,2.7/-.4/c/{0\to1}/+,0/-.4/d/{1\to0}/-}
 {\node[draw,rounded corners,minimum width=14mm,fill=white,label={[font=\footnotesize,text=rust,inner sep=1pt]north east:$\sgn$}] (\id) at (\x,\y) {$\val$};}
\draw[arr,pine] (a)--(b); \draw[arr,pine] (b)--(c); \draw[arr,pine] (c)--(d); \draw[arr,pine] (d)--(a);
\node[above=1mm of a] {$y_1$};\node[above=1mm of b] {$y_2$};
\node[left=2mm of a] {$x_1$};\node[left=2mm of d] {$x_2$};
\node[anchor=west,align=left] at (4.3,.35) {Add one unit on the diagonal.\\Remove one unit on the other two arcs.\\[2pt]Cost: $8\to4$.};
\end{tikzpicture}}
\newcommand{\prunepic}{\begin{tikzpicture}[x=1.8cm,y=.88cm]
\draw[draw=rust,fill=rust!8] (.5,0) rectangle (1.5,1);
\draw[draw=pine,fill=pine!8] (3,0) rectangle (4,1);
\foreach \x/\y in {.6/.75,.9/.22,1.4/.6,3.1/.77,3.5/.27,3.9/.62}{\node[target] at (\x,\y) {};}
\draw[->,slate] (-.23,0)--(4.5,0) node[right]{$z_1$};
\foreach \x in {0,1,2,3,4}{\draw (\x,.07)--(\x,-.07) node[below=1pt,font=\scriptsize]{\x};}
\node[source,label=above:{$x_i$}] at (0,0) {};
\node[above] at (1,1.02) {Inspect};
\node[above] at (3.5,1.02) {Skip};
\node[below] at (1,-.5) {$0.5^2-2=-1.75$};
\node[below] at (3.5,-.5) {$3^2-2=7$};
\end{tikzpicture}}
\newcommand{\liftpic}{\begin{tikzpicture}[x=1cm,y=1cm]
\node[source,label=left:{$A_1\ (3)$}] (a) at (0,1) {};
\node[source,label=left:{$A_2\ (2)$}] (b) at (0,-.5) {};
\node[target,label=right:{$B_1\ (2)$}] (c) at (2.1,1) {};
\node[target,label=right:{$B_2\ (3)$}] (d) at (2.1,-.5) {};
\draw[very thick,pine] (a)--node[above]{2} (c); \draw[pine] (a)--node[pos=.4,above right=-1pt]{1} (d);
\draw[very thick,pine] (b)--node[below]{2} (d);
\draw[arr] (3.5,.25)--node[above]{lift} (4.9,.25);
\node at (7.3,.20) {$\begin{array}{c|cc|cc}
 &y_1&y_2&y_3&y_4\\ \hline
 x_1&1&0&0&0\\ x_2&0&1&1&0\\ \hline x_3&0&0&0&2
 \end{array}$};
\end{tikzpicture}}
\newcommand{\sweeppic}{\begin{tikzpicture}[x=.64cm,y=.64cm]
\foreach \pos/\variant in {0/0,8/1}{
\begin{scope}[shift={(\pos,0)}]
\fill[pine!7] (0,0) rectangle (4,4);
\draw[step=1,gray!60,thin] (0,0) grid (4,4);
\draw[slate,thick] (0,0) rectangle (4,4);
\ifnum\variant=0 \foreach \k in {2}{\draw[slate,very thick] (\k,0)--(\k,4) (0,\k)--(4,\k);}
\else \foreach \k in {1,3}{\draw[slate,very thick] (\k,0)--(\k,4) (0,\k)--(4,\k);}
\fi
\node[source] at (1.68,1.52) {}; \node[source] at (2.32,1.52) {};
\end{scope}}
\draw[arr] (4.55,2)--node[above,align=center,font=\scriptsize]{shift by\\one grid step} (7.45,2);
\node[below] at (2,-.15) {Separate subproblems};
\node[below] at (10,-.15) {Shared subproblem};
\end{tikzpicture}}
\newcommand{\auctionpic}{\begin{tikzpicture}[x=.62cm,y=.47cm]
\foreach \x/\title in {0/Before,9/After}{
\begin{scope}[shift={(\x,0)}]
\node[above] at (2.6,6.8) {\title};
\draw[->,slate] (.15,0)--(.15,6.7);
\ifnum\x=0 \node[rotate=90,font=\scriptsize] at (-.35,3.45) {Adjusted cost $c_{ij}-v_j$};\fi
\foreach \j/\val in {1/1,2/4,3/6}{
\pgfmathsetmacro{\score}{(\x>0 && \j==1)?4.5:\val}
\fill[rust!65] ({1.5*\j-.37},0) rectangle ({1.5*\j+.37},\score);
\node[above,font=\scriptsize] at ({1.5*\j},\score) {\pgfmathprintnumber{\score}};
\node[below] at ({1.5*\j},0) {$y_{\j}$};}
\end{scope}}
\draw[arr] (5.3,3.2)--node[above,align=center,font=\scriptsize]{$v_1$ drops\\by $3.5$} (8.8,3.2);
\end{tikzpicture}}
\newcommand{\integerforestpic}{\begin{tikzpicture}[x=1cm,y=1cm]
\foreach \name/\x/\lab in {t1/0/$y_1$,t2/5/$y_2$}
  \node[draw=rust,fill=rust!8,minimum width=8mm,minimum height=7mm] (\name) at (\x,0) {\lab};
\foreach \name/\x/\lab in {s1/2.5/$x_1$,s2/7.5/$x_2$}
  \node[circle,draw=pine,fill=pine!8,inner sep=3pt] (\name) at (\x,0) {\lab};
\foreach \src/\dst/\before/\after in {s1/t1/2.1/2,s1/t2/0.2/0,s2/t2/1.1/1}
  \draw[arr] (\src) -- node[midway,above]{\before} node[midway,below]{\after} (\dst);
\node[anchor=east,font=\scriptsize] at (-.4,.26) {Perturbed};
\node[anchor=east,font=\scriptsize] at (-.4,-.26) {Recovered};
\end{tikzpicture}}
\newcommand{\gridpic}{\begin{tikzpicture}[x=1cm,y=1cm]
\node[process] (a) at (0,0) {$\begin{matrix}0&\infty&\infty\\\infty&\infty&\infty\\\infty&\infty&1\end{matrix}$};
\node[process] (b) at (4.3,0) {$\begin{matrix}0&1&4\\\infty&\infty&\infty\\5&2&1\end{matrix}$};
\node[process] (c) at (8.6,0) {$\begin{matrix}0&1&4\\1&2&2\\4&2&1\end{matrix}$};
\draw[arr] (a)--node[above,font=\scriptsize]{along rows} (b);
\draw[arr] (b)--node[above,font=\scriptsize]{along columns} (c);
\node[below=1mm of a] {$H_0=-g$};\node[below=1mm of b] {$H_1$};\node[below=1mm of c] {$H_2=\mathcal T g$};
\end{tikzpicture}}

\newcommand{\certpic}{\begin{tikzpicture}[x=1.35cm,y=1.35cm]
\draw[dashed,slate] (2,0)--node[below,font=\scriptsize]{$r_{21}=4$} (0,0);
\draw[pine,thick,-{Stealth}] (.06,.06)--node[above,sloped,font=\scriptsize]{1 unit} (.95,.95);
\draw[pine,thick,-{Stealth}] (1.94,.06)--node[above,sloped,font=\scriptsize]{1 unit} (1.05,.95);
\node[target,label=above:{$y_2$}] at (1,1) {};
\node[source,label=below right:{$x_2$}] at (2,0) {};
\node[rectangle,draw=rust,very thick,inner sep=4pt] at (0,0) {};
\node[source,label=below left:{$x_1=y_1$}] at (0,0) {};
\node[align=left,anchor=west] at (3.25,.50) {One unit stays at the origin.\\Two units arrive at $y_2$.\\The dashed pair carries no flow.};
\end{tikzpicture}}

\newcommand{\auctionracepic}{\begin{tikzpicture}[x=1cm,y=1cm]
\node[optional] (input) at (0,0) {Uniform\\assignment};
\node[process] (auc) at (4,0.85) {Start with auctions\\$\lceil T/2\rceil$ threads};
\node[process] (sim) at (4,-0.85) {Start without auctions\\$\lfloor T/2\rfloor$ threads};
\node[optional] (af) at (7.7,.85) {Final simplex};
\node[optional] (sf) at (7.7,-.85) {Final simplex};
\node[process] (out) at (11,0) {Stop and join\\return one plan};
\draw[arr] (input.east)--(auc.west); \draw[arr] (input.east)--(sim.west);
\draw[arr] (auc)--(af); \draw[arr] (sim)--(sf);
\draw[arr] (af.east)--(out.west); \draw[arr] (sf.east)--(out.west);
\end{tikzpicture}}

\newcommand{\crossingpic}{\begin{tikzpicture}[x=5cm,y=1.5cm,font=\small]
\draw[->,slate] (-.05,0)--(1.13,0) node[right] {$u=x-A$};
\draw[->,slate] (0,-.08)--(0,1.22) node[above] {cost};
\draw[pine,very thick,domain=0:1,samples=35] plot (\x,{\x*\x});
\draw[rust,thick,dashed,domain=0:1,samples=35] plot (\x,{(1-\x)*(1-\x)});
\node[anchor=south west,rust] at (.12,.80) {$(u-1)^2$};
\node[anchor=west,pine] at (1.01,1) {$u^2$};
\draw[densely dotted] (.5,0)--(.5,.25);
\fill (.5,.25) circle[radius=1.7pt];
\foreach \pos/\tick in {0/0,.5/{1/2},1/1}
  \draw (\pos,.03)--(\pos,-.03) node[below] {$\tick$};
\end{tikzpicture}}

\newcommand{\certscalepic}{\begin{tikzpicture}[x=1cm,y=1cm,font=\footnotesize]
\begin{scope}
\node at (2.1,1.55) {Normalized dual violation};
\draw[->,slate] (-.15,0)--(4.65,0);
\foreach \x/\lab in {0/0,4/{10^{-9}}}
  \draw (\x,.07)--(\x,-.08) node[below] {$\lab$};
\fill[pine] (.931,0) circle (2pt);
\node[above,pine] at (.931,.12) {$2.33\times10^{-10}$};
\draw[rust,dashed] (4,.11)--(4,.68) node[above] {tolerance};
\end{scope}
\begin{scope}[xshift=6.9cm]
\node at (2.0,1.55) {Arc cost minus $2^{56}$};
\draw[->,slate] (-.15,0)--(4.55,0);
\foreach \x/\lab in {0/0,2/8,4/16}
  \draw (\x,.07)--(\x,-.08) node[below] {$\lab$};
\draw[rust,dashed] (2,.11)--(2,.68) node[above] {midpoint};
\fill[pine] (.25,0) circle (2pt);
\node[above,pine] at (.25,.16) {exact $+1$};
\end{scope}
\end{tikzpicture}}

\newcommand{\repaircostpic}{\begin{tikzpicture}[x=1cm,y=1cm,font=\footnotesize]
\foreach \offset/\repaired in {0/0,6.6/1}{
\begin{scope}[xshift=\offset cm]
\node[source] (s0) at (0,0) {}; \node[source] (s1) at (3.4,0) {};
\node[target] (t0) at (0,1.45) {}; \node[target] (t1) at (3.4,1.45) {};
\draw[arr,pine] (s0)--node[left] {$1$}(t0);
\ifnum\repaired=0
\draw[arr,pine] (s1)--node[right] {$1$}(t1);
\node[above] at (0,1.52) {short by $e$}; \node[above] at (3.4,1.52) {excess $e$};
\node[below] at (1.7,-.25) {Trial diagonal, cost $2$};
\else
\draw[arr,pine] (s1)--node[right] {$1-e$}(t1);
\draw[arr,rust] (s1)--node[above right,inner sep=2pt] {$e$}(t0);
\node[above] at (0,1.52) {receives $1+e$}; \node[above] at (3.4,1.52) {receives $1-e$};
\node[below] at (1.7,-.25) {Feasible repair, cost $3$};
\fi
\end{scope}}
\end{tikzpicture}}

\usepackage[colorlinks=true,linkcolor=pine,citecolor=pine,urlcolor=pine]{hyperref}
\hypersetup{pdftitle={deblais: A Network Simplex for Exact Optimal Transport in Linear Memory},pdfauthor={Jean-Baptiste Keck},pdfsubject={Algorithms for discrete optimal transport in deblais}}
\newcommand{\lib}{\texttt{deblais}}
\newcommand{\U}{\mathcal U}
\newcommand{\cost}{\mathcal C}
\newcommand{\one}{\mathbf{1}}
\newcommand{\dist}{\operatorname{dist}}

\newcommand{\fig}[3]{\begin{figure}[htbp]\centering #1\caption{#2}\label{#3}\end{figure}}

\begin{document}
{\small\sffamily\color{pine} SOFTWARE AND METHODS \hfill 7 DECEMBER 2026}\par
\vspace{2mm}
{\LARGE\bfseries\raggedright deblais: A Network Simplex for Exact Optimal Transport in Linear Memory\par}
\vspace{2mm}
{\large Jean-Baptiste Keck}\par
{\small Équipe EDP, Laboratoire Jean Kuntzmann (LJK), Grenoble, France}\par
\href{https://github.com/keckj/deblais/releases/tag/v1.2.3}{Software release 1.2.3}
\quad\href{https://github.com/keckj/deblais/tree/a7afa606a61caa0bba17c0b50a5d0f0111283b9f}{Source at a7afa60}\quad\href{https://keckj.github.io/deblais/}{Documentation}\par
\vspace{3mm}
{\small\leftskip=8mm\rightskip=8mm
\textbf{Abstract.}
\lib{} is an exact solver for optimal transport between discrete measures: a C++17 library with a Python interface that solves the balanced, unregularized linear program between two clouds of weighted sites and returns a sparse plan with dual potentials. The widely used network simplex of Bonneel et al.\ stores a cost for every pair of sites. The network simplex of \lib{} computes costs from the coordinates, discards blocks of targets with a geometric bound, and keeps only a spanning tree and bounded candidate pools: at fixed dimension, its memory is linear in the number of sites. A coarse plan along a Hilbert curve gives a warm start, a separable transform prices Cartesian grids with squared distances, and a verifier bounds the error of returned plans.

On independent clouds of 100\,000 sites each, uniform in a square, with exactly balanced masses, \lib{} took a median of 3.25\,s on one thread of an AMD EPYC 9655 and 0.662\,s on sixteen over three instances; the simplex phase alone of Bonneel's solver took 1\,298\,s and 770\,s, 399 and 1\,164 times as long, and its process peaked at 170\,GB against at most 332\,MB. POT's lazy solver took 2\,500\,s on one thread and peaked at 2.65\,GB. \lib{} was the fastest on each of the 42 instances, from 1\,000 sites up. With $10^8$ sites per cloud in the plane, where the cost table would fill 80 petabytes, single solves on 192 threads took 64.6 minutes with random real masses and 17.4 hours with equal masses. On DOTmark images of side 512, where Bonneel's solver returned no plan under our limits, \lib{} solved all 450 pairs with medians of 15.4\,s on one core and 3.30\,s on sixteen. GridOT, an exact solver for grids, was often faster below side 128; at side 256 its one-core median on ten pairs was 12.2\,s against 2.59\,s. The approximate BSP-OT had the lowest median times from side 64, with single couplings costing 27 to 55\% more than exact plans in the median.\par}
\suppressfloats[t]

\section{Introduction}\label{sec:intro}
Optimal transport measures the least cost of moving one distribution of mass onto another~\cite{kantorovich,peyre}. Between $n$ sources and $m$ targets it is a linear program with one variable per pair of sites, $nm$ in all. A basic optimal solution ships mass on at most $n+m-1$ pairs: the answer is sparse even though the problem is dense. A widely used exact solver for discrete measures is the network simplex of Bonneel et al.~\cite{bonneel}, an adaptation of which is the dense exact solver of the POT library~\cite{pot}. It stores the cost of every pair, which takes $8\times10^{10}$ bytes in binary64 for $10^5$ sites per cloud and would take $8\times10^{16}$ for the largest problem measured here, with $10^8$ sites per cloud. Since its release 0.9.7, POT also offers a lazy exact solver that recomputes the distances from the coordinates, and a solver for sparse cost matrices~\cite{potrelease}. The release notes give the memory of the lazy solver as $O(n+m)$; its implementation keeps two bits of state for every pair, $nm/4$ bytes, and prices every pair as the dense solver does. Section~\ref{sec:pot} times this lazy solver against \lib{}. The solver for sparse cost matrices optimizes only over the pairs that the caller lists, so it answers a different question, and it is not measured in this paper. Other methods avoid the cost table by restricting or by changing the problem. Shielding methods certify optimality from a sparse set of inequalities chosen by geometry~\cite{schmitzer,gridot}; multiscale schemes solve coarse problems first, refine their support and can return approximate couplings~\cite{gerber}; entropic regularization solves a smoothed objective by matrix scaling~\cite{cuturi}. Section~\ref{sec:lift} relates the warm start to multiscale schemes, and Section~\ref{sec:related} compares how other sparse solvers choose arcs.

\pagebreak
\textbf{The network simplex in brief.}
A basic plan of the transport problem ships mass along a spanning tree of the bipartite graph between sources and targets, with $n+m-1$ arcs (Figure~\ref{fig:pivotgraph}). The tree fixes one potential per site, $f_i$ for a source and $g_j$ for a target, through $f_i+g_j=c_{ij}$ on its arcs. Any other arc then has the reduced cost $r_{ij}=c_{ij}-f_i-g_j$, which needs only its two sites and their potentials. An arc is eligible when its reduced cost is negative beyond a rounding threshold, and pricing is the search for eligible arcs. A pivot adds an eligible arc to the tree, which closes one cycle. It pushes as much mass $\theta$ around the cycle as the arcs that lose mass allow, removes an arc of the cycle whose flow reaches zero, and adds a constant to the target potentials of the subtree thus cut off while subtracting it from its source potentials. The cost falls by $\theta\lvert r_{ij}\rvert$. In exact arithmetic, a basic plan is optimal when no arc has a negative reduced cost (Section~\ref{sec:problem}); the threshold allows for rounding. We call the $m$ arcs of a source its row.
\fig{\pivotgraphpic}{One pivot of the network simplex, with masses $a=(2,1,1)$ and $b=(1.5,1,1,0.5)$. Thick arcs form the tree and carry their flows; the potentials beside the sites satisfy $f_i+g_j=c_{ij}$ on them, which gives their costs, and the gray arcs are the other pairs. The arc $(x_2,y_1)$, of cost 1 and reduced cost $-2$, closes the cycle $x_2y_1x_1y_2$, whose signs mark the arcs that gain and lose mass. Arc $(x_2,y_2)$ limits the step to $\theta=0.5$ and leaves the tree, and the cost falls by $\theta\lvert r_{21}\rvert=1$. In the shaded subtree the source potentials fall by 2 and the target potentials rise by 2, so every reduced cost changes by at most 2.}{fig:pivotgraph}

\lib{} is a network simplex too, but it solves the unregularized linear program without forming it. Exact means here that the solver targets an optimal basic solution of this linear program on the given masses, not a regularized or approximate coupling; it works in binary64 arithmetic, stops on the threshold of Section~\ref{sec:simplex}, and leaves the error bound of a returned plan to the verifier of Section~\ref{sec:cert}. On point clouds the cost of a pair is a power of the Euclidean distance between its two sites, computed from their coordinates whenever it is needed. The $nm$ arcs of the complete bipartite graph between the clouds thus remain implicit. The simplex stores the coordinates, the potentials, a spanning-tree basis and, for each source, a pool of candidate arcs, 48 at most by default; at fixed dimension these occupy storage linear in $n+m$.

Linear storage moves the limit on the size of a problem from memory to time. The largest problems solved here have $10^8$ sites in each cloud, hence $10^{16}$ pairs. On one node with 192 threads, eight of the nine cases at that size, in two to four dimensions and three mass regimes, returned with optimal status, and the ninth was stopped at a limit of 30 hours; the planar ones took from 64.6 minutes with random real masses to 17.4 hours with equal masses (Section~\ref{sec:clouds}). That status is the solver's own: the plans of these runs were not kept for the verifier. We are not aware of a reported solve of the unregularized problem between two discrete clouds of this size in dimension two or more. Semi-discrete methods, which transport a density onto a point cloud, report $10^8$ points and more~\cite{levy}.

Two questions follow. How can a network simplex choose entering arcs, and establish that none remains, without listing the arcs? And how can it start close enough to an optimum to reduce the need for passes over all $nm$ pairs? Figure~\ref{fig:route} summarizes the answers. A full pass still costs up to $nm$ cost evaluations when its geometric screening discards nothing, and the number of passes is not bounded here: the claim is linear storage and measured times, not a complexity bound.
\fig{\roadmap}{The decomposition path. A coarse solve on groups of sites and its lift give a first plan; local problems on cells redistribute the mass of each cell, and an exact cell optimum cannot increase cost. The forest extracted from them, or a starting basis built by an auction on a whole level, starts the final simplex. That simplex alternates full pricing passes over the implicit graph, by blocks of targets or, on grids, by separable transforms, with a pool phase that pivots on the arcs of the pools. When a full pass at the final threshold finds no eligible arc, the solver checks feasibility, restores the output and returns. The simplex stops with its stall flag set when a pass finds eligible arcs on which the pool phase makes no pivot, except on the first pass after a greedy or supplied start (Section~\ref{sec:simplex}). The direct simplex enters this loop without either warm-start step.}{fig:route}

The paper makes the following contributions.
\begin{itemize}\setlength{\itemsep}{1pt}\setlength{\parskip}{0pt}
\item \emph{A network simplex on the implicit graph} (Section~\ref{sec:simplex}). It follows the classical candidate-list pivot rule~\cite{mulvey}, with one list per source, its \emph{pool}, but stores no arc outside the tree and the pools. A full pricing pass accounts for all $nm$ pairs at fixed potentials and computes their costs from the coordinates; for each source it skips the blocks of targets whose bounding box shows that the pass would retain none of their arcs. The arcs it finds refill the pools, on which the simplex pivots until the next pass. Row keys let this pool phase skip rows that cannot hold an eligible arc, and helper threads refresh them on large problems. Only a full pass without an eligible arc, at the final threshold, ends the simplex normally.
\item \emph{A geometric warm start} (Sections~\ref{sec:lift} to~\ref{sec:race}). A coarse problem on the centroids of groups of consecutive sites along a Hilbert curve selects group pairs. Leaf elimination lifts the coarse forest to a feasible plan on the sites. Local problems on staggered cells then redistribute the mass of each cell, and an exact cell optimum cannot increase cost. Auctions can solve the uniform assignments among these problems. Under the automatic policy, nonuniform integer masses whose total is below a limit are solved with perturbed marginals, and integer flows are recovered on the support that the simplex returns.
\item \emph{Separable pricing on Cartesian grids} (Section~\ref{sec:grid}). For the squared distance, the separable distance transform~\cite{felzen}, computed axis by axis, screens each price field of a pass; a guarded pass can clear the whole grid, and if any row fails the guard the block pricer searches the full problem. The implementation locates the crossings of the parabolas by offsets from their centers rather than by absolute positions, which rounding can shift when the coordinates are large, and integrates the transform into the pricing of the simplex.
\item \emph{A verifier for returned plans} (Section~\ref{sec:cert}). It bounds the objective error by two terms: a dual correction computed source by source, and the cost of restoring the marginals. Tests that normalize a dual violation by the largest pair cost, or that look only at a marginal residual, accept plans that these terms reject.
\item \emph{Measurements} against Bonneel's network simplex, against the lazy solver of POT and on DOTmark (Sections~\ref{sec:bonneel} to~\ref{sec:clouds}). On independent clouds of 100\,000 sites each, uniform in a square, \lib{} took a median of 3.25\,s on one thread and 0.662\,s on sixteen, where the simplex phase alone of Bonneel's solver took 1\,298\,s and 770\,s. The lazy solver of POT took 2\,500\,s on one thread on the same clouds. All 2\,250 DOTmark instances were solved on one and sixteen cores; Bonneel's solver, with a one-core median of 126\,s at side 128 against 0.456\,s for \lib{} on the same ten pairs, returned no plan on one core beyond that side, where its calls reached the limit of 3\,600\,s or were skipped. From side 128 the \lib{} call had the shorter recorded time in 58 of the 59 one-core comparisons with a plan returned by Bonneel's solver, GridOT or MatryoshkaIIO (the three exact solvers of Section~\ref{sec:cpusolvers}), and in all 60 on sixteen cores, where GridOT and MatryoshkaIIO remain sequential; at side 32 on one core, GridOT had the shorter recorded time on 199 of the 450 pairs and the lower CPU time on 425. Clouds with up to $10^8$ sites each were solved in two to four dimensions.
\end{itemize}
Section~\ref{sec:computes} shows the interface, and Section~\ref{sec:problem} states the problem, its units, and the explicit routes and costs that the same simplex accepts. Sections~\ref{sec:simplex} to~\ref{sec:grid} describe the solver, from the simplex to the warm start and the grid pricer. Section~\ref{sec:cert} explains how to use and check a returned plan. Sections~\ref{sec:bonneel} to~\ref{sec:clouds} report the measurements, Section~\ref{sec:reproducibility} the implementation and its reproduction, Section~\ref{sec:related} how other sparse solvers choose arcs, and Section~\ref{sec:discussion} the limits of the measurements.

\section{What deblais computes}\label{sec:computes}
The call \texttt{deblais.solve(x, y, a, b)} takes point coordinates and nonnegative masses; omitting the masses selects uniform probabilities on each cloud. For gridded masses, \texttt{solve\_grid(a, b, spacing=h)} supplies the physical spacing. Both calls return sparse triplets in the original indices, the transport cost, a numerical solver status and, by default, dual potentials. The solve runs on CPU. For PyTorch the wrapper keeps the native objective in the forward pass, casts it to the output floating dtype, and differentiates using the occupied arcs and potentials. The Python build exposes its largest precompiled geometric dimension as \texttt{deblais.max\_dim} (8 by default). Here we study dimensions $d\ge2$. ``Sparse'' refers to the support of a basic optimal plan, at most $n+m-1$ arcs, and not to a sparsity-promoting regularization.

In the example below, half the mass moves one step of length $1/2$, giving squared-distance cost $1/8$.
\par\smallskip\noindent\begin{minipage}{\linewidth}\begin{verbatim}
import numpy as np, deblais
a = np.array([[.75, 0.], [0., .25]])
b = np.array([[.25, .50], [0., .25]])
plan = deblais.solve_grid(a, b, spacing=.5)
assert plan.cost == 0.125
\end{verbatim}\end{minipage}\par\smallskip
\section{The transport problem, units and orientation}\label{sec:problem}
Let $x_i,y_j\in\mathbb R^d$, $d\ge2$, with nonnegative masses $a_i,b_j$ of common total $M>0$. Write $c_{ij}=\|x_i-y_j\|^p$ for $p>0$, with $\|\cdot\|$ the Euclidean norm. The balanced Kantorovich problem and its dual are~\cite{kantorovich,peyre}
\begin{equation}
 V=\min_{P\in\U(a,b)}\underbrace{\sum_{ij}P_{ij}c_{ij}}_{\cost(P)}
 =\max_{f_i+g_j\le c_{ij}}\bigl(a^\mathsf T f+b^\mathsf T g\bigr),\qquad
 \U(a,b)=\{P\ge0:P\one=a,\ P^\mathsf T\one=b\}.
 \label{eq:lp}
\end{equation}
For $p\ge1$, $V=M\,W_p^p(a/M,b/M)$. The dual variables $f_i$ and $g_j$ are the \emph{potentials} of the sites, also called their prices. Define the reduced cost $r_{ij}=c_{ij}-f_i-g_j$. For a feasible plan the primal cost minus the dual objective at $(f,g)$ equals $\sum_{ij}P_{ij}r_{ij}$. Thus $r_{ij}\ge0$ on every pair and equality on the positive support prove optimality. For a basic plan that support is a forest of at most $n+m-1$ arcs. The stopping threshold of the solver is described in Section~\ref{sec:simplex}; a numerical example and the checks of a returned plan appear in Section~\ref{sec:cert}. For exponents $p\le2^{-12}$ the library works on a shifted and rescaled cost; its documentation describes this case, which this paper leaves aside.

\textbf{Active sites and flow units.}
A site of zero mass is \emph{empty} and carries no flow; the other sites are \emph{active}. The geometric solver removes an empty site, keeps its original index and extends the dual after solving (Section~\ref{sec:grid}); the matrix path of Section~\ref{sec:matrix} keeps it in the graph. When a discrepancy in the input totals is accepted by the relative balance tolerance (Python default \mbox{\texttt{mass\_tolerance}~$=10^{-6}$}), Equation~\eqref{eq:lp} refers to the balanced data, with the target masses scaled to the source total. With real flows the solver rescales the stored target masses when the binary64 totals of the two sides differ, and leaves them unchanged when these totals coincide; a later restoration of the forest uses the original target masses.

On $n$ active sources and $m$ active targets, the marginal equations have rank $n+m-1$ when every pair is a permitted route, as for geometric costs. A physical transportation basis is then a bipartite spanning tree that may contain zero-flow arcs. On a sparse set of routes with $\kappa$ connected components (Section~\ref{sec:matrix}), the rank is $n+m-\kappa$ and a basis is a spanning forest. For integral marginals its basic flows are integral: at a leaf the only incident arc carries the residual mass of that vertex, and removal of the leaf preserves integrality. For uniform marginals set $\gamma=\gcd(n,m)$. Each unit carries mass $M\gamma/(nm)$; sources supply $m/\gamma$ units and targets receive $n/\gamma$. Multiplying the unit-flow objective by $M\gamma/(nm)$ restores the reported cost. Automatic selection uses integer flows for square uniform assignments and real flows for rectangular uniform problems. Integer flows also require fewer than $2^{29}-1$ units in the simplex and, when the unit mass is subnormal, that $m/\gamma$ units recover the uniform source mass exactly. When the uniform cases above do not apply, integral masses with equal totals below that limit also give integer flows; Section~\ref{sec:integer} describes how the automatic policy computes them. Otherwise automatic selection uses real flows, and an explicit request for integer flows raises an error. Geometric costs and potentials use floating-point arithmetic.

\textbf{Separate centering for squared distances.}
Let $\bar x,\bar y$ be the respective mass-weighted means, $x_i'=x_i-\bar x$, $y_j'=y_j-\bar y$ and $\Delta=\bar x-\bar y$. Expanding the squared distance gives
\begin{equation}
 c_{ij}=c'_{ij}+s_i+t_j,\qquad
 c'_{ij}=\|x_i'-y_j'\|^2,\quad
 s_i=2x_i'\cdot\Delta+\|\Delta\|^2,\quad t_j=-2y_j'\cdot\Delta .
 \label{eq:center}
\end{equation}
On every feasible plan the change in objective is $a^\mathsf T s+b^\mathsf T t=M\|\Delta\|^2$. Consequently the same plans minimize the centered and original costs. Restoring $f_i=f_i'+s_i$ and $g_j=g_j'+t_j$ also preserves every reduced cost. This permits centering each cloud on its own mean even when the two means are far apart. The solver applies this freedom only where it helps. It leaves a coordinate unshifted when the two means agree in it, and it does not center the clouds separately for other exponents. When the first solve of a call has lowered its stopping threshold, stalled or recorded zero mean cost $\bar c$ per unit of shipped mass (all three are described in Section~\ref{sec:simplex}), and the last-resort solve of that section has not replaced its result, the solver bounds the norm $\zeta$ of the error that rounding of the shifted coordinates introduces in a difference $x_i'-y_j'$. An error $\zeta$ changes a mean squared distance $\bar c$ by at most $2\zeta\sqrt{\bar c}+\zeta^2$. The solver converts $\bar c$ to the squared coordinate units of $\zeta$; if then $\zeta>10^{-10}\sqrt{\bar c}$, the problem is solved once more. In the second solve a coordinate keeps both shifts when both subtractions are exact in floating point; otherwise the solver translates one cloud by the difference of the two means if that subtraction is exact, and neither cloud if not.

\fig{\hilbertpic}{One orientation of a Hilbert traversal of a $4\times4$ grid. Four consecutive ranks form each shaded group. The solver can summarize a run of sorted sites by its centroid during coarsening or by a containing box during pricing. Group sizes may differ between the two operations.}{fig:hilbert}
\textbf{Ordering and transposition.}
Coordinates are quantized in a common box to compute Hilbert keys~\cite{skilling}. The order in Figure~\ref{fig:hilbert} illustrates spatial locality. All transport costs still use the point coordinates. Poor locality can weaken the box bound~\eqref{eq:box} without invalidating it. When the working prices of the simplex cannot be represented in the input units, the solver instead chooses coordinate units, which can remove a common origin, and keeps both clouds in input order. Input order is also retained when the width of the common box or its reciprocal is not finite. A second choice exploits the bijection $P\mapsto P^\mathsf T$ under exchange of the clouds and potentials. In certain large uniform assignments a sampled spacing heuristic chooses the bidding side of the auctions (Section~\ref{sec:auction}) once, before solving. The library maps the resulting plan and prices back to the user's orientation. The optional race in Section~\ref{sec:race} instead compares two starting policies.

\subsection{Transport on supplied routes and costs}\label{sec:matrix}
The geometric solver can use a distance bound to skip whole groups of targets. For a table of arbitrary unit costs, the structure available to the solver is the set of permitted routes $E$. The objective is $\sum_{(i,j)\in E}c_{ij}P_{ij}$ with the same marginal equations and $P_{ij}=0$ outside $E$. Permitted routes may carry finite signed unit costs. In the dual, only pairs in $E$ impose an inequality. With equal totals, the sparse problem is feasible if and only if $\sum_{i\in I}a_i\le\sum_{j\in N(I)}b_j$ for every source subset $I$, where $N(I)$ is the set of targets that have a permitted route from a source of $I$~\cite{gale}.

The \texttt{solve\_matrix} call accepts a dense cost table or a SciPy sparse matrix. For a dense PyTorch cost tensor, an optimal coupling supplies the cost derivative at differentiability points. A stored zero in CSR is a free route. An omitted entry forbids shipment. Take supplies $(3,1)$, demands $(2,2)$ and the following costs and flows, with a dash for the absent route:
\[
 c=\begin{pmatrix}0&5\\ -&2\end{pmatrix},\qquad
 P=\begin{pmatrix}2&1\\ 0&1\end{pmatrix}.
\]
The first target can receive mass only from the first source. This fixes both remaining shipments and the objective $0\cdot2+5\cdot1+2\cdot1=7$. The dual $f=(0,-3)$, $g=(0,5)$ has the same value. Constructing this graph by dropping zeros from a dense table would remove its only route to the first target.
\par\smallskip\noindent\begin{minipage}{\linewidth}\begin{verbatim}
from scipy.sparse import csr_matrix
C = csr_matrix(([0., 5., 2.], ([0, 0, 1], [0, 1, 1])), shape=(2, 2))
plan = deblais.solve_matrix(C, a=[3, 1], b=[2, 2])
\end{verbatim}\end{minipage}\par\smallskip

\textbf{Computing costs on demand.}
A C++ callable passed to \texttt{solveCost} can instead evaluate $c(i,j)$ for any pair. Python's \texttt{solve\_jit} compiles a dimension-specific C++17 kernel on Linux from a C++ lambda or from an expression constructed with SymPy or Symox. For instance, with $u=x_i-y_j\in\mathbb R^2$, the cost $4u_1^2+u_2^2$ gives a horizontal displacement four times the cost of an equal vertical displacement. The Python JIT supports mass gradients with potentials enabled. Coordinate gradients are available for the default squared cost; a custom JIT cost rejects them. The generic callable path evaluates every pair once before solving, to reject costs that are not finite and to bound the largest absolute cost, and then evaluates rows on demand for pricing. It avoids storing the dense cost array but keeps an initial scan of all $nm$ pairs. CSR pricing examines permitted arcs. The geometric bounds in Section~\ref{sec:simplex} require additional structure on the cost.

A coupling can be checked against its own cost representation by summing $c_{ij}P_{ij}$ over its support, checking the marginals and testing dual inequalities on permitted routes. Equality of the feasible primal and dual objectives then establishes optimality. The public \texttt{certify<D>} discussed in Section~\ref{sec:cert} takes geometric coordinates and a positive distance exponent. After solving, the matrix and callable paths reset the price of each source to the minimum of $c_{ij}-g_j$ over its permitted routes, or to zero when it has none, so the dual is feasible by construction in exact arithmetic. In binary64 each source price is stepped down by one unit in the last place whenever an extended-precision evaluation of $c_{ij}-f_i-g_j$ is negative, so the dual inequalities hold up to the error of that evaluation. These two paths then check tightness on shipped arcs and the gap between the two objectives, and report \texttt{stalled} when rounding prevents confirmation.

\section{Pricing and pivoting on an implicit graph}\label{sec:simplex}
The transportation simplex~\cite{dantzig}, in its network form~\cite{ahuja,cunningham} and as implemented for transport by Bonneel et al.~\cite{bonneel}, seeks an improving arc outside its tree. Pricing by reduced cost is an instance of column generation~\cite{dantzigwolfe}. The shortlist method first searches low-cost destinations~\cite{shortlist}. Here global pricing replenishes a bounded pool for each source. This is the candidate-list pivot rule of network simplex codes~\cite{mulvey,lemonflow}, with one list per source: a full pass is its major iteration and the pool phase its minor iterations. What differs is that the major iteration prices arcs that are never stored and discards blocks of targets by a geometric bound, and that the minor iterations skip rows by keys. The paragraphs below follow Figure~\ref{fig:route}: the stored data, the two phases, one pivot, the screening of target blocks, row keys, the stopping threshold, pivots and raw flows, and stalls. The paragraph on pricing helpers describes the threads used on large problems and can be skipped on a first reading.

\textbf{Implicit arcs, tree and pool.}
On a geometric problem every one of the $nm$ pairs is a permitted route, and the solver does not materialize the $n\times m$ cost table. The solver keeps the coordinates, from which it computes $c_{ij}$ when it prices an arc, and two small sets of arcs (Figure~\ref{fig:implicit}). The basis is a spanning tree on the sites and an artificial root; it carries the flows and determines the potentials. An \emph{artificial arc} links a site to the root; flow from the root to a site pays an \emph{artificial price} that exceeds the cost of any path of real arcs, and a feasible plan leaves no flow on these costly arcs. The subtrees that hang from the root are the \emph{artificial components} of the basis. Potentials belong to sites, not to arcs, so the reduced cost of any arc can be recomputed from the coordinates of its two sites and their two potentials. The pool holds, by default, up to 48 arcs per source with their costs (option \texttt{pool}). Entering the tree does not remove an arc from its pool, and an arc that leaves the tree returns to the pool of its source when there is room.

\textbf{Full passes and the pool phase.}
The simplex alternates two phases. A full pricing pass fixes the potentials and retains, for each source, its arcs of most negative reduced cost below minus the threshold of the pass: at most 32 of them, or 8 from $2\times10^4$ source rows on. A block of targets is skipped when the lower bound~\eqref{eq:box} on its reduced costs is not below minus the threshold or, once that many arcs are retained for the source, not below the worst of them; a skipped block can thus hold eligible arcs that the pass would not have retained. From the second pass on, let $\bar r$ be the mean of $\lvert r_{ij}\rvert$ over the arcs that entered since the previous pass and whose reduced cost did not involve the artificial price, halved from $2\times10^4$ source rows on, and zero if no pivot qualifies. When the pass finds an eligible arc and $\bar r$ exceeds the threshold, it keeps instead the arcs of reduced cost below $+\bar r$, so that nearly eligible arcs enter the pool too. The arcs found join the pool of their source; each new arc replaces the arc of highest reduced cost of a full pool. The pool phase then prices pool arcs alone, at potentials that change with every pivot. Its scan visits the sources with a stride coprime with their number, so that consecutive visits are far apart; it collects four rows that it cannot skip, or eight from $10^6$ source rows on, prices their pool arcs and pivots on the most negative eligible arc among them. After a complete round of the sources without a pivot, or earlier when the blocks that store the tree must be laid out again, another full pass follows. A full pass that finds no eligible arc ends the simplex, unless the stopping threshold below must be lowered, in which case the solver prices again. At fixed dimension the stored data therefore grow linearly with $n+m$, while a full pass evaluates up to $nm$ reduced costs; the screening below can skip whole blocks of them.\looseness=-1
\fig{\implicitpic}{Arcs stored by the simplex, for $n=8$ sources and $m=16$ targets in Hilbert order, with blocks of four targets for legibility instead of 128. The tree drawn here has $n+m-1=23$ arcs between sites; its arc to the artificial root is not drawn. The pool keeps a few candidate arcs per source; an arc that enters the tree is not removed from its pool, as on rows 3 and 6. A full pass for source $x_5$ discards the two outer blocks with the bound~\eqref{eq:box}, computes the reduced costs of the two inner blocks and finds one eligible arc, which joins the pool of $x_5$. Every other arc is implicit at this instant: its cost is computed from the coordinates of its two sites when it is priced.}{fig:implicit}

\textbf{One entering arc, one cycle.}
Given a spanning-tree basis, the tree potentials are determined by $f_i+g_j=c_{ij}$ on the basic arcs, up to the gauge $(f+\lambda\one,g-\lambda\one)$. Adding a nonbasic arc $(i,j)$ closes a unique cycle. Assign alternating signs along it, starting with $+1$ on the entering arc, to obtain a direction $\xi$ with zero row and column sums. The ratio test and the change in cost are
\[
 \theta=\min_{e:\xi_e=-1}P_e,\qquad P'=P+\theta\xi,\qquad
 \cost(P')-\cost(P)=\theta r_{ij}.
\]
The last equality follows because all the tree arcs are tight and the potential terms cancel. A negative reduced cost improves the objective when $\theta>0$. A zero step changes the basis alone. The leaving arc follows Cunningham's rule for strongly feasible trees~\cite{cunningham}, which excludes cycling in the classical method. Warm-started bases, flows rounded to zero below a tolerance and pooled pricing take the implementation outside that result, so we make no termination claim. Figure~\ref{fig:pivotgraph} shows a pivot on the bipartite graph, and Figure~\ref{fig:pivot} another in matrix coordinates.
\fig{\pivotpic}{A pivot, drawn in matrix coordinates. With $(c_{ij})=\left(\begin{smallmatrix}0&2\\4&2\end{smallmatrix}\right)$, take $(2,2)$ as a zero-flow basic arc and enter $(1,1)$. The arrows trace the cycle. Each box gives its flow before and after the pivot. Arc $(2,1)$ limits the step to one unit and leaves the tree.}{fig:pivot}

\textbf{Screening a whole target block.}
For a block $B$ in a box $H_B$, let $G_B=\max_{j\in B}g_j$. Monotonicity of the distance power yields
\begin{equation}
 \min_{j\in B}r_{ij}\ \ge\ \dist(x_i,H_B)^p-f_i-G_B .
 \label{eq:box}
\end{equation}
\fig{\prunepic}{Two target boxes seen by a source at the origin, with $p=2$, $f_i=0$ and $G_B=2$ for both. The near box needs inspection. Every arc to the far box has positive reduced cost and can be skipped. The closest point of a box need not be a target.}{fig:prune}

Gerber and Maggioni prune target subtrees with distance and potential bounds~\cite[Sec.~3.4.1]{gerber}. Here~\eqref{eq:box} screens groups of Hilbert blocks, then individual blocks (Figure~\ref{fig:prune}). A pass can still visit all $nm$ pairs. A guarded binary32 filter for $p=2$ sends uncertain cases to binary64. The pool can admit nearly eligible arcs.

\textbf{Skipping rows in the pool phase.}
A pivot adds a constant to the target potentials of one subtree and subtracts it from its source potentials (Figure~\ref{fig:pivotgraph}), which changes every reduced cost by at most the absolute value of that constant. The pool phase accumulates these absolute values in a total $\Sigma$; when a pivot moves a subtree between artificial components, the potentials of the subtree also change by a multiple of the artificial price, and the absolute value of that change is added too. When the scan prices a row, it stores as the key of the row $K=\Sigma+\rho$, where $\rho$ is the least reduced cost of the pool arcs of the row outside the tree; when the scan refuses one of these arcs on the exact cycle test described below with the stopping threshold, the key is lowered to at most $\Sigma$, so that the row is visited again. The scan skips a row after reading its key alone when $K-\Sigma>8\epsilon_{\rm mach}\Sigma$, where $\epsilon_{\rm mach}=2^{-52}$ is the machine epsilon of binary64: no pool arc of the row can then have become eligible, while a key equal to $\Sigma$ makes the scan price the row (Figure~\ref{fig:scan}). Adding an arc to the pool of a row, or removing one of its arcs from the tree, resets the key so that the row is priced again.
\fig{\scanpic}{Row keys in the pool phase, with accumulated shift $\Sigma=5$. Each box is a scan position holding one source row, and its number is the key of that row: a row priced when $\Sigma$ was 2, with least reduced cost 4 among its pool arcs outside the tree, received the key 6 and is skipped until $\Sigma$ reaches 6. Ahead of the scan, a row whose key exceeds $\Sigma$ cannot have an eligible pool arc and is skipped. The shaded rows, whose keys no longer exceed $\Sigma$, are priced by the scan itself, which alone pivots. Helper threads refresh the keys of the chunks that follow that of the scan and publish the least key of each chunk, drawn here with eight positions instead of 128. The last chunk, of least key 6, is skipped without reading its rows.}{fig:scan}

\textbf{Pricing helpers.}
With more than one thread, helper threads (by default six, and at most the OpenMP threads minus one) price the rows of the chunks that follow that of the scan, up to 32 chunks ahead, refresh their keys and publish, for each chunk of 128 scan positions, the least key of its rows; the scan then skips a chunk whose minimum admits no eligible arc. Helpers run from $10^5$ source rows, or from $2\times10^4$ when both clouds have fewer than $3\times10^5$ sites. The one-core DOTmark solves therefore do not use them, while sixteen-core solves from side 256 and the large point-cloud solves can. The pivoting thread makes a sequence counter odd while it changes the tree and even afterward, and a helper discards what it priced if the counter moved, as in a sequence lock. While helpers run, they read tree nodes, block offsets, the arc count and tree mask of each row, pool entries, row keys and the accumulated potential shift through relaxed atomic loads, and write row keys and chunk minima through relaxed atomic stores. The pivoting thread writes the state that helpers read, and reads the row keys and chunk minima, through relaxed atomic operations; its plain reads concern data that no helper writes. The counter and the memory fences validate what a helper observed; a read that the counter later invalidates is therefore stale, not a data race. A pivot resets the key of the row whose arc leaves the tree and the minimum of its chunk; a helper that wrote either of them rereads the counter after a full fence and resets what it wrote if a pivot started. The helpers only decide which rows the scan skips. They stop before each full pricing pass, which recomputes reduced costs from the potentials. Only full pricing can establish ordinary successful termination.

\textbf{Stopping threshold.}
In a full pass an arc is eligible only when its computed reduced cost is below $-\vartheta$, where $\vartheta$ is the threshold of the pass. Until it is lowered, the threshold of a pass is $16\epsilon_{\rm mach}(C_{\rm box}+L)$, an allowance for the rounding of $c_{ij}-f_i-g_j$ that is not a proved bound in every dimension, where $C_{\rm box}$ bounds the largest pair cost from the coordinate extrema and $L$ is the largest absolute finite tree-potential component on that pass. When no arc is eligible, the final simplex of the geometric solver, unlike the coarse and local solves, compares this threshold with the scale of the objective. Over the tree arcs with positive flow that do not touch the artificial root, it sums the shipped mass $S$ and the objective $C'$ from the stored costs (the costs that the simplex keeps with its tree and pool arcs), both in the flow and cost units of the simplex. For $p=2$ it adds $S\,o$, where $o$ estimates $\|\Delta\|^2$ in~\eqref{eq:center} from below in the same units, from the two shifts actually applied and the unperturbed masses, with an allowance for the rounding of the centered means; for other exponents $o=0$. The sum $Q=C'+S\,o$ is a working estimate of the objective in these units, computed in floating point and, after a perturbation of the masses, for the perturbed marginals; it is not a proved lower bound on $\cost(P)$. A common rescaling of masses or of costs leaves the ratio of $S$ times the threshold to $Q$ unchanged. When $C'>0$ and $S$ times the threshold of the pass exceeds $10^{-9}Q$, the solver lowers the threshold to $10^{-10}Q/S$, computed on that pass, and prices again; later passes use at most this value, which a later pass can lower again. After a lowering the simplex no longer uses dynamic trees (introduced with the pivots below), and an eligible arc enters only if the cost of the cycle it closes is below $-\vartheta$. That cost is summed exactly from the stored costs along the tree path; in this sum an arc from a source $i$ to the artificial root costs the potential $f_i$ that the warm start gave that source (zero without a warm start), and the root has potential zero. A pass whose eligible arcs are all refused makes no pivot. The simplex therefore stops normally only after a pass with no eligible arc on which, for its final tree, $C'=0$ or $S\vartheta\le10^{-9}Q$.

When $C'=0$ every positive arc between sites has zero stored cost; if no flow remains on the artificial arcs, no plan has lower stored cost, since stored costs are nonnegative. Let $V_w$ be the optimal value of the problem that the simplex solves, with the stored costs and the simplex masses, perturbed if they were. In exact arithmetic, if a plan feasible for that problem with no flow on the artificial arcs is supported on the basis and every reduced cost satisfies $r_{ij}\ge-\vartheta$, then $(f-\vartheta\one,g)$ is dual feasible and the plan's objective exceeds $V_w$ by at most $S\vartheta$, because on a tight basis that objective equals the dual objective of $(f,g)$ and $S$ is then the total mass. On a final pass with $C'>0$ the excess would therefore be at most $10^{-9}Q$ if $Q$ and the computed reduced costs were exact. In floating point this is not a certificate. The returned flows meet the marginals only to the tolerance given below; the unlowered threshold is an allowance based on $C_{\rm box}+L$, not a proved bound; the rounding error of a computed reduced cost can exceed a lowered threshold by orders of magnitude when $C_{\rm box}$ is much larger than the mean cost per unit of shipped mass (Section~\ref{sec:certscale}); and a comparison between artificial components also involves the artificial price, which exceeds the cost of any path of real arcs. The check that does bound the error of a returned plan is the verifier of Section~\ref{sec:cert}.

\textbf{Pivots and raw flows.}
Each pivot rechecks eligibility. Large bases use blocked Euler tours for path and subtree updates and, until the threshold is lowered, dynamic trees~\cite{sleator}. Initialization can route flow through the artificial root. For a cycle through that root the pivot identity applies to the augmented objective. The code tracks artificial and finite costs separately. Its feasibility test accepts a maximum flow per costly artificial arc of at most $10^{-9}(\sum_i a_i+\sum_j b_j)$ in internal flow units. With real flows, the raw flows are also checked before the output is restored, unless the last-resort solve described below has already replaced them. They are first required to be finite and nonnegative and compared with the masses site by site, with tolerance $\max\bigl(10^{-9}a_i,\min(64\epsilon_{\rm mach}M,10^{-6}a_i)\bigr)$ at a source of mass $a_i$, and likewise with $b_j$ at a target; the allowance $64\epsilon_{\rm mach}M$, capped at $10^{-6}$ times the mass of the site, admits the rounding that pivots leave on the total mass. The raw flows are accepted immediately if they pass this test and the sum $e$ of the relative $L^1$ residuals of the two sides satisfies $(e+4\epsilon_{\rm mach})C_{\rm box}\le10^{-9}\bar c$. Here $C_{\rm box}$ bounds the internal cost of moving one unit, and $\bar c$ is the last value of $C'/S$ recorded on a pass with no eligible arc and $S>0$, which is the final pass when the simplex stops normally with $S>0$; $\bar c=0$ if no pass recorded a value. Otherwise the solver solves the marginal equations on the support forest and rounds the shipments to binary64. If that forest cannot carry the marginals, or its shipments are not representable, flows that passed the per-site test can still be kept when $\mu C_{\rm box}\le10^{-9}\bar c$, where $\mu$ bounds the fraction of the total mass that must be reassigned to restore both marginals; the recovery paths of the next paragraph, and weights so extreme that the forest is solved in dyadic arithmetic, do not use this exception. Only otherwise does the solver start again from a one-dimensional projection. The returned plan's marginal error can also be checked directly (Section~\ref{sec:cert}).

\textbf{Stalls.}
When a full pass finds eligible arcs but the scan of the pool that follows makes no pivot, the simplex stops with its stall flag set, except on the first pass after a supplied starting basis or after the greedy basis that the cost-matrix solver of Section~\ref{sec:matrix} builds from the arcs of its first pools. The simplex then ends as stalled if the largest flow on a costly artificial arc is within the feasibility tolerance above, and as infeasible otherwise. Infeasible is an internal outcome, not a status of the call: the solver then turns to its recovery paths and raises an error if none of them reaches a feasible plan. The last of these paths, the \emph{last-resort solve}, is a simplex on the costs of the original coordinates and units; the restart from a one-dimensional projection falls back on it as well. A call returns only \texttt{optimal} or \texttt{stalled}, and the checks that follow the simplex can still change that status.

\section{Lifting a coarse transport plan}\label{sec:lift}
Let a source group $A$ comprise consecutive sites in the spatial order. Its mass and location are $a_A=\sum_{i\in A}a_i$ and $X_A=a_A^{-1}\sum_{i\in A}a_ix_i$. Target groups give $b_B,Y_B$ in the same way. A recursive solve with the cost of the call at the centroids, $\|X_A-Y_B\|^p$, returns the coarse plan $\bar P$. These centroid costs describe a different transport problem. The purpose of a coarse arc is to identify a group pair in which to distribute fine mass. Mérigot solves a sequence of coarsened semi-discrete problems, each started from the previous one~\cite{merigot}. Schmitzer and Schnörr solve a coarse problem on a hierarchical partition and use it to restrict and verify the variables of finer levels~\cite{schmitzerschnorr}. Oberman and Ruan restrict the linear program on a finer grid using the support on a coarser grid~\cite{oberman}. Gerber and Maggioni describe how to distribute coarse transport mass among descendants in an adaptive hierarchy~\cite[Sec.~3.3]{gerber}. HiRef constructs paired partitions from low-rank transport subproblems for assignments~\cite{hiref}. In \lib{} the coarse support is a forest, which permits an explicit lift by leaf elimination (Figure~\ref{fig:lift}).

\fig{\liftpic}{A coarse forest and one feasible lift. Circles and squares carry group totals in parentheses. Arc labels give coarse flows. The fine rows have masses $(1,2,2)$ and the columns $(1,1,1,2)$. Summing the four matrix blocks recovers the three coarse flows and the zero in block $A_2\times B_1$.}{fig:lift}

\textbf{Why a leaf can be filled.}
Assume that the coarse plan satisfies its marginals. The positive support of a coarse basic plan is a forest. We seek a feasible fine plan satisfying
\begin{equation}
 \sum_{i\in A,\,j\in B}P_{ij}=\bar P_{AB}\quad\hbox{for all coarse pairs}.
 \label{eq:lift}
\end{equation}
Take a residual leaf $A$ with neighbor $B$. Its remaining supply equals the flow on its only remaining coarse arc, and the residual demand of $B$ is at least that amount. Within $A\times B$, visit pairs in order of increasing distance and transfer the smaller of the remaining supply and demand at their endpoints. A complete visit exhausts the leaf: any two endpoints with mass left at the end would both have had mass when their pair was visited. Remove the leaf and repeat, exchanging supply and demand for a target leaf. Induction proves~\eqref{eq:lift} and the fine marginals in exact arithmetic. Every feasible lift supported on this coarse forest has the same block sums, uniquely determined by the coarse marginals. In exact arithmetic the greedy lift also has acyclic fine support: each positive transfer exhausts an endpoint permanently. The first arc of a putative positive cycle would exhaust a vertex before the second arc of the cycle could carry flow. Distance ordering can change the cost of the lift.

\textbf{What is inherited from the coarse dual?}
Let $w_A=\sum_B\bar P_{AB}$ be the mass that the coarse plan ships from $A$, equal to $a_A$ when that plan is feasible, and let $T_A=w_A^{-1}\sum_B\bar P_{AB}Y_B$ be the barycentric image of the group. The estimate below is skipped when $w_A\le0$ or the potential $f_A$ that the coarse solve gave the group is not finite. With the cell sweeps of Section~\ref{sec:cells} enabled, the source potential estimate passed to a finer level, in the sign convention of~\eqref{eq:lp}, is
\[
 \widehat f_i=f_A+2(x_i-X_A)\cdot(X_A-T_A)+\|x_i-X_A\|^2.
\]
The correction equals $\|x_i-T_A\|^2-\|X_A-T_A\|^2$. This identity explains the extrapolation for squared costs. The estimate helps align prices across components of the fine forest. Even for $p=2$, it supplies no guarantee that all fine inequalities hold. At other exponents the same rule is heuristic. Feasibility of the lifted \emph{flows} comes from leaf elimination, whereas verification of the final \emph{potentials} requires a global search.

\section{Local transport on staggered cells}\label{sec:cells}
Given a feasible plan $P\in\U(a,b)$, partition its sources into cells $I$ and solve locally for
\[
 b_j^I=\sum_{i\in I}P_{ij},\qquad
 Q^I\in\U\bigl((a_i)_{i\in I},b^I\bigr).
\]
Stacking feasible $Q^I$ preserves the marginals because the rows are disjoint and $\sum_I b^I=b$. Each old restriction is feasible, so an exact local solve cannot raise cost. One round of these local solves over the cells of a partition is a \emph{cell sweep}. When a cell is a uniform assignment (all its masses equal) and its auction completes with $\varepsilon$-complementary slackness, the excess over the local optimum is at most $\varepsilon\sum_{i\in I}a_i$, with $\varepsilon$ in cost per unit mass (Section~\ref{sec:auction}).
The staggered cells (Figure~\ref{fig:sweep}) follow domain decomposition for transport~\cite{benamou,bonafini}. They use up to three coordinates to group sites and all $d$ to evaluate costs. Canceling a cycle of the support, by pushing flow in its direction of nonpositive cost until an arc empties, preserves marginals without increasing cost.
\fig{\sweeppic}{Heavy lines delimit cells. Shifting the partition by one grid step, half a cell, lets the marked sources trade target shares.}{fig:sweep}

With $k$ positive arcs covering $k$ sources and $k$ targets, each vertex has degree one. The local auction, used by default only when $k\ge64$, writes the first arc's mass $q$ on every match, preserving all marginals exactly when every input arc carries $q$. The solver checks exact equality of the stored masses before taking this path. Unequal masses go to the local simplex with the incoming row and column sums.

\textbf{A weighted cell control.}
Both clouds have sites $(i,0)$ for $0\le i<64$. We initialize a cell sweep with the identity. With alternating masses $1,2,1,2,\ldots$, the sweep skips the auction and preserves all 96 units with zero measured marginal error. With mass 2 throughout, one auction completes and preserves all 128 units. The public decomposition calls also return the identity with zero cost and status \texttt{optimal} (real flows, one thread, \texttt{min\_size=16}). These controls are recorded in \path{reproduction/weighted_cell.csv}.

\section{Auction prices for uniform assignments}\label{sec:auction}
For $N$ sites per cloud with common mass $q=M/N$, an optimal plan exists of the form $P_{ij}=q\,\mathbf 1_{j=\sigma(i)}$ for a permutation $\sigma$. Dividing by $q$ turns transport into assignment. At eligible levels and inside cells the hierarchy can use a Bertsekas auction with floating-point dual variables~\cite{bertsekas}. Bidder $i$ claims the target with smallest adjusted cost $w_{ij}=c_{ij}-v_j$, displacing its owner. Here $v_j$ stands for the target potential $g_j$ of~\eqref{eq:lp}, which this section calls the price of target $j$; it is the negative of the price in~\cite{bertsekas}: a bid lowers $v_j$, which makes that target more expensive for all bidders. In a reverse auction targets bid for sources~\cite{reverseauction}. With \texttt{reverse\_bids} enabled (off by default), the solver can switch direction within a long phase, retaining the partial assignment, exchanging the price roles and rebuilding candidate lists. Both directions work on one assignment. Successive phases reduce $\varepsilon$~\cite{epsscaling}.\looseness=-1
\fig{\auctionpic}{One bid with an exact runner-up and $\varepsilon=0.5$. The bars give one bidder's adjusted costs. Target 1 wins at cost 1. Its price decreases by $4-1+0.5=3.5$. The bidder now holds a target within $0.5$ of its best alternative.}{fig:auction}

\textbf{The guarantee for a completed phase.}
Suppose the assignment is complete and satisfies $\varepsilon$-complementary slackness, $w_{i,\sigma(i)}\le u_i+\varepsilon$ for every $i$, where $u_i=\min_jw_{ij}$. Then $(u,v)$ is dual feasible. Since the permutation uses each target exactly once,
\[
 0\le\cost(P_\sigma)-V
 \le\cost(P_\sigma)-q\Bigl(\sum_i u_i+\sum_jv_j\Bigr)\le M\varepsilon .
\]
For unit flows the bound is $N\varepsilon$; for probability masses it is $\varepsilon$. If all costs are multiples of $\omega>0$, permutation objectives are spaced in multiples of $q\omega$, so $N\varepsilon<\omega$ suffices for exact optimality in exact arithmetic. Geometric inputs generally lack such a known spacing. An interrupted phase does not establish this estimate. The phase budget counts bids. Its exhaustion permits a fallback to the simplex. Candidate-list refreshes are outside this count. After too many interrupted auctions, a solve turns its auctions off.

\textbf{Searching while the prices move.}
A short candidate list for each bidder carries a lower bound $L_i$ on all adjusted costs outside the list. While bids go forward, $v_j$ can only decrease, so a valid old lower bound remains valid. If the list fails to establish a winner, the solver refreshes it. At fixed prices, let $w_2$ be the smaller of the second listed cost and $L_i$. For a validated winner $j$, $w_{ij}\le w_2\le\min_{k\ne j}w_{ik}$. Lowering $v_j$ by $w_2-w_{ij}+\varepsilon$ gives the new owner adjusted cost $w_2+\varepsilon$, within $\varepsilon$ of its best alternative. Figure~\ref{fig:auction} uses an exact runner-up.

For squared distances define $h_j=\|y_j\|^2-v_j$. Given a slope $\lambda\in\mathbb R^d$, setting $\mu_B=\min_{j\in B}(h_j-\lambda\cdot y_j)$ gives an affine lower bound on a block. Expanding the squared norm then gives
\[
 \min_{j\in B} (c_{ij}-v_j)
 \ \ge\ \|x_i\|^2+\mu_B+\min_{z\in H_B}(\lambda-2x_i)\cdot z .
\]
The last minimum is attained at a box corner. The code estimates the slope from sources assigned to the block; the bound holds for any slope. This and a distance-to-box bound can exclude whole blocks during refreshes. These bounds validate a winner in exact arithmetic. In binary64 the affine bound can round above the cost that it bounds, for instance with coordinates near $2^{30}$, so a completed auction does not by itself certify $\varepsilon$-complementary slackness, even with one worker. The final simplex prices the original problem.

\section{Transport with nonuniform integer masses}\label{sec:integer}
An assignment moves one common unit per bidder. An integer-weighted source may instead send several units to one target and split the rest among others. Bertsekas and Castañon extend the auction to such transportation problems~\cite{transportauction}. Here the simplex exploits a small perturbation of the marginals to break ties in its ratio test. For geometric costs in dimension at least two, the automatic flow policy selects perturbation when at least one active marginal is nonuniform, both consist of integer masses, and their common total is below $536\,870\,911=\lfloor(2^{31}-1)/4\rfloor$ units, a quarter of the largest signed 32-bit integer. The \texttt{flows="integer"} setting selects integer simplex arithmetic directly.

\textbf{Perturb the masses, recover the flows.}
Perturbing a linear program to handle degeneracy goes back to Charnes~\cite{charnes}. Here the solver generates fixed-seed positive increments $\alpha_i,\beta_j$, normalized to sum to $0.4$ on each side. It solves for $a+\alpha$ and $b+\beta$ in binary64 with the same stored costs as the unperturbed simplex. The rounded perturbed totals generally differ slightly; the simplex treats the difference like any rounding-level imbalance, and the recovery below uses only the original integers, so exact balance of the perturbed problem is never required. The argument below concerns the exact perturbed problem and explains why recovery succeeds; the implementation does not rely on it and verifies the recovered flows directly. To see why the returned support can carry the original masses, consider an exact feasible forest for the perturbed problem. Write $\mathrm{ex}(K)=\sum_{i\in K}a_i-\sum_{j\in K}b_j$ for net supply in a vertex set $K$, and $\widetilde{\mathrm{ex}}(K)$ for its perturbed value. Then
\[
  |\widetilde{\mathrm{ex}}(K)-\mathrm{ex}(K)|=
  \left|\sum_{i\in K}\alpha_i-\sum_{j\in K}\beta_j\right|\leq 0.4 .
\]
Each component has $\widetilde{\mathrm{ex}}(K)=0$, so its integer $\mathrm{ex}(K)$ is zero. Cut a forest arc and take $K$ on the source endpoint's side. Its perturbed flow is $\widetilde{\mathrm{ex}}(K)\ge0$. Its original flow $\mathrm{ex}(K)$ is an integer greater than $-1$, hence nonnegative. Peeling leaves implements these cut equations in linear time: assign the leaf's remaining mass to its sole arc, subtract it at the neighbor and discard the leaf. Zero-flow arcs disappear (Figure~\ref{fig:integerforest}).

\fig{\integerforestpic}{Recovery on a tree. The original masses are $(2,1)$ on each side. Adding $(0.3,0.1)$ to the sources and $(0.1,0.3)$ to the targets gives the arc flows above the tree. The labels below it are recovered from the original masses. The middle arc disappears.}{fig:integerforest}

An original flow of at least one unit implies a perturbed flow of at least $0.6$. Thus if a feasible dual is tight on the positive arcs of the perturbed optimum, it is tight on every positive recovered arc, with the same costs. Complementary slackness then proves optimality for the original marginals with those stored costs. This argument is exact. In binary64 the increments can be smaller than the rounding unit of the largest cut flows, and the perturbation then only acts as a heuristic tie-breaker. The recovery does not rely on it: leaf elimination with the original integers is exact, and the implementation requires solver status \texttt{optimal} and checks that leaf elimination balances every component with nonnegative flows. A failed attempt restarts the simplex on the original integers.

\section{Parallel bidding and the choice of a starting plan}\label{sec:race}
At fixed prices, the greedy choice in Section~\ref{sec:auction} is the target with the lowest adjusted cost. Different sources can make that choice concurrently and bid for the same target. There are two distinct levels of parallelism. Within an auction, workers compete for individual targets. Across a solve, the optional \texttt{race\_auction} mode runs two independent decompositions on the same input, one with auctions and one without.

\textbf{Who gets the target?}
Bertsekas and Castañon study synchronous and asynchronous auctions for assignment~\cite{parauction}. In \lib{}, each worker takes a share of the unassigned sources and follows the chain of displaced owners. At fixed prices, let $w_1$ be the winning adjusted cost and let $w_2$ be the smaller of the second cost on the candidate list and the lower bound for omitted targets. For target $j$ the bidder proposes $v_j-(w_2-w_1)-\varepsilon$. It acquires the target's atomic lock and commits the offer only if it still lowers that target's price. On acceptance the target changes owner, and the worker queues its displaced owner to bid again. On rejection the bidder recomputes its offer. A queue of fewer than 4\,096 sources is processed serially. For example, suppose two workers propose prices $-2$ and $-3$ for a target priced at zero. If $-2$ commits first, $-3$ can displace its owner. If $-3$ commits first, the offer of $-2$ must be recomputed.

\fig{\auctionracepic}{Two independent solves for a total budget of $T$ threads. The first numerical optimum requests cancellation. The losing branch can stop during initialization or final pricing. The caller waits for both branches.}{fig:race}

The per-target lock serializes commits. In the \href{https://github.com/keckj/deblais/blob/a7afa606a61caa0bba17c0b50a5d0f0111283b9f/include/deblais/detail/auction.hpp}{C++ implementation}, candidate scans read prices outside that lock while other workers can lower them. These reads, and the stores made under the lock, are relaxed atomic operations: a scan can see a stale price but not a torn one. The lock enforces only that a committed offer lowers the price of its target. An offer computed from prices read at different times can leave its bidder more than $\varepsilon$ above its best alternative, so completion of a concurrent phase does not by itself establish the $\varepsilon$-complementary slackness that the bound of Section~\ref{sec:auction} requires. Nor do the fixed-price arguments establish termination of the concurrent implementation. The code checks the bid budget between parallel rounds, and a round can exceed it.

\textbf{Racing two starting policies.}
For an eligible assignment, \texttt{deblais.solve(x, y, threads=32, race\_auction=True)} gives 16 threads to each branch (Figure~\ref{fig:race}). Each branch constructs its own support and, if still active, runs a final simplex on the full graph. The first branch to publish numerical status \texttt{optimal} sets a shared stop flag. The other polls the flag; the caller waits for both branches to exit. If neither reports \texttt{optimal}, an available stalled plan may be returned. The plan carries one branch's arcs, prices and counters. Its elapsed time includes the other branch's shutdown.

The option is off by default. It requires OpenMP, auctions enabled, no active outer parallel region, and at least two available threads. Both active supports must be uniform with the same size $N\ge64$, the selected method must be decomposition and $N$ must exceed its coarsest-level size. In Python, \texttt{plan.stats["auction\_won"]} identifies the returned branch (\texttt{True} or \texttt{False}); a single solve reports \texttt{None}. In an active race the auction branch can try a full-assignment auction once at the finest level even if too many interrupted auctions have turned its auctions off. Eligibility checks and bid limits still apply. Reverse bids are separately selectable.

\FloatBarrier
\section{Quadratic transport on Cartesian grids}\label{sec:grid}
The \texttt{solve\_grid} interface places sites at physical coordinates determined by an origin and spacing along each axis. The two grids may have different shapes and spacings. Their active sites enter the same transport solver. Auricchio et al.\ exploit additive costs to reformulate the entire histogram problem as a flow on a layered graph~\cite{auricchio}. Jacobs and Léger use fast $c$-transforms in a back-and-forth dual solver on grids~\cite{jacobs}. Here one transform tests the inequalities at fixed prices during a simplex pass. Define the $c$-transform
\[
 (\mathcal T g)(x)=\min_{y\in Y}\bigl(\|x-y\|^2-g(y)\bigr).
\]
Dual feasibility is equivalent to $f(x)\le(\mathcal T g)(x)$ at every source. Although the marginal constraints couple transport across coordinates, this minimization at fixed prices separates across axes.

For $Y=\prod_kY_k$, $X=\prod_kX_k$, start with $H_0(y)=-g(y)$ and set
\[
 H_k(x_{1:k},y_{k+1:d})=
 \min_{t\in Y_k}\bigl\{(x_k-t)^2+H_{k-1}(x_{1:k-1},t,y_{k+1:d})\bigr\}.
\]
Nested minima give $H_d=\mathcal T g$. On each line the candidate sites define parabolas centered at $t$. The algorithm builds their lower envelope in order of center and reads it at the ordered query coordinates~\cite{felzen}. It propagates an attaining target index along with the value. Figure~\ref{fig:grid} shows the two passes on a small grid. Number the axes in pass order. With $S_k=\prod_{\ell\le k}|X_\ell|\prod_{\ell>k}|Y_\ell|$, the envelope computations of pass $k$ take $O(S_{k-1}+S_k)$ operations. Shrinking axes are processed before expanding axes, so intermediate arrays have at most $\max(|X|,|Y|)$ entries. For two grids of the same shape, $|X|=|Y|$, the envelope computations take $O(d|X|)$.
\fig{\gridpic}{A squared-distance transform on a $3\times3$ unit grid. The two finite entries in $H_0$ have heights 0 and 1. After the row pass only two rows are finite. After the column pass, for example, the rightmost entry of the middle row is $\min(4+1,1+1)=2$.}{fig:grid}

\textbf{Extending the dual to empty sites.}
First assign each empty source $f_i=\min_{j:b_j>0}(c_{ij}-g_j)$. Then assign each empty target $g_j=\min_i(c_{ij}-f_i)$ over \emph{all} sources. The order covers pairs of two empty sites as well. These variables have zero weight in the objective, and the extension preserves feasibility of an initially feasible dual. Sources are extended first, which gives empty sources their largest admissible potentials. If the dual on the active sites is optimal, the extended pair is optimal too, and it is one element of the subdifferential of the value along balanced variations; at empty sites this set is generally not a singleton. These statements hold in exact arithmetic. Sources and targets are those of the internal orientation, so after a transposition the caller's targets are extended first. The solver evaluates the construction in binary64. With the squared cost, when the direct minima would evaluate more than $64d$ pair costs per site of the two clouds and both clouds are detected as filled grids, it attempts the separable transform, which returns a candidate minimizing site, and reevaluates the cost of that pair in binary64 to set the potential; otherwise it evaluates the minima directly.

\textbf{Pricing the grid.}
On a detected grid the pricer places $+\infty$ at empty target sites and transforms each applicable internal price field (up to two when artificial arcs are relevant). The propagated target index identifies a candidate minimizer for each row. The solver reevaluates its cost in binary64. When the numerical guard permits it to clear every row, pricing can terminate. This guard is a rounding allowance for the envelope values, not a proved error bound. If any row fails the guard, the block pricer searches the full problem to refill the pools. The DOTmark records give elapsed time, without per-instance counts of calls to either pricer.

\textbf{Checking a returned plan.}
In the public potential convention the largest signed violation is $\max_i(f_i-\mathcal T g(x_i))$. Let $N_X$ and $N_Y$ count the listed sites of each side, zero-mass sites included. When $N_XN_Y>64d(N_X+N_Y)$ and both clouds are detected as filled grids, the full squared-grid check searches target blocks independently of the pricing envelope; otherwise it enumerates the pairs. Bounds exclude a block only when it cannot improve the row maximum. The transform's complexity estimate applies to pricing.

\subsection{Translation and the grid certificate}\label{sec:gridshift}
Translating both grids by the same vector preserves every squared distance. It can nevertheless change a floating-point decision about which parabola attains the lower envelope. For two centers $z_k<z_l$ and finite heights $\eta_k,\eta_l$, let $s$ be the query at which $(s-z_k)^2+\eta_k=(s-z_l)^2+\eta_l$. Forming the absolute crossing by subtracting $\eta_k+z_k^2$ from $\eta_l+z_l^2$ and dividing by $2(z_l-z_k)$ can lose small differences. For example, set $A=2^{40}$, $z_k=A$, $z_l=A+1$ and both heights to zero. Rounding $(A+1)^2$ to binary64 gives $A^2+2A$: the unit term is already lost before subtraction. The computed crossing is $A$, although the true crossing $A+1/2$ is representable (Figure~\ref{fig:crossing}).

The implementation writes $\Delta_{kl}=z_l-z_k$ and $\rho=(\eta_l-\eta_k)/(2\Delta_{kl})$. The same equation gives
\[
  s-z_k=\rho+\Delta_{kl}/2,\qquad s-z_l=\rho-\Delta_{kl}/2 .
\]
When constructing the envelope, the routine compares the first offset to the start of the interval owned by parabola $k$. If parabola $l$ joins the envelope, it stores the second offset. Queries compare $x-z_l$ with the stored offset. For instance, at centers $2^{52}$ and $2^{52}+1$ with equal heights, the relative offsets are $+1/2$ and $-1/2$. Both are representable in binary64, even though the absolute crossing $2^{52}+1/2$ is not. Each center still enters and leaves the envelope at most once.

\fig{\crossingpic}{Equal-height parabolas in local coordinates. Their crossing at $u=1/2$ lies half a grid step from either center. With $A=2^{40}$ the absolute squared-center formula places it at $u=0$.}{fig:crossing}

\textbf{A control with known primal and dual values.}
Use the same $32\times16$ unit-spaced grid on both sides, with mass $1/512$ per site and zero-based grid indices. The identity coupling with zero prices is optimal. In the test coupling, exchange the destinations at $(1,0)$ and $(2,0)$, set $f_{(1,0)}=2$, and leave all other prices zero. The primal cost and the dual objective at the supplied prices both equal $2/512$. Both marginal residuals vanish, yet the diagonal inequality at $(1,0)$ is violated by 2. The dual objective at the supplied prices is therefore inadmissible as a lower bound. The identity costs zero. Enumerating all $512^2$ pairs gives a maximum dual violation of $2/(31^2+15^2)=2/1\,186$ after normalization by the largest pair cost. Table~\ref{tab:gridshift} repeats the check at four origins.

\begin{table}[htbp]\centering\small
\begin{tabular}{lccc}\toprule
Common $x$ offset & Exhaustive violation & \texttt{certify} violation & Swap accepted\\\midrule
$0$ & $2/1\,186$ & $2/1\,186$ & No\\
$+2^{40}$ & $2/1\,186$ & $2/1\,186$ & No\\
$-2^{40}$ & $2/1\,186$ & $2/1\,186$ & No\\
$+2^{52}$ & $2/1\,186$ & $2/1\,186$ & No\\\bottomrule
\end{tabular}
\caption{The full geometric check at four representable origins. The valid identity is accepted in all four controls. Violations are normalized by the largest pair cost.}\label{tab:gridshift}
\end{table}

This tests supplied plans independently of how the solver constructs them. The full check uses the independent block search, so this control exercises the verifier under translation; it does not exercise the pricing envelope, whose relative offsets are not tested empirically here. The supplement supplies \path{reproduction/grid_certificate.cpp} and \path{reproduction/grid_certificate.csv}.

\section{Using and checking the returned plan}\label{sec:cert}
Return to the pivot in Figure~\ref{fig:pivot}. Put $x_1=(0,0)$, $x_2=(2,0)$, $y_1=(0,0)$, $y_2=(1,1)$, with $a=(2,1)$ and $b=(1,2)$ (Figure~\ref{fig:cert}). The cost matrix of Figure~\ref{fig:pivot} is exactly the matrix of squared distances. At the final plan, choosing the additive normalization $f_1=0$ gives
\[
 P^\star=\begin{pmatrix}1&1\\0&1\end{pmatrix},\qquad
 f=(0,0),\quad g=(0,2),\qquad
 (r_{ij})=\begin{pmatrix}0&0\\4&0\end{pmatrix}.
\]
The positive arcs are tight, all reduced costs are nonnegative and both objective values are 4. These facts verify the result without replaying any pivot.

\fig{\certpic}{The transport in Figure~\ref{fig:pivot} shown at its physical coordinates. A circle and a square coincide at the origin. The two solid arrows each have squared length 2, so the total cost is 4. The unused pair is the only one with positive dual slack.}{fig:cert}

\par\smallskip\noindent\begin{minipage}{\linewidth}\begin{verbatim}
import numpy as np
import deblais

x = np.array([[0., 0.], [2., 0.]])
y = np.array([[0., 0.], [1., 1.]])
plan = deblais.solve(x, y, np.array([2., 1.]), np.array([1., 2.]))
# plan.cost is 4. The arcs are in plan.source, plan.target, plan.mass.
# Potentials are returned up to a constant t: (f + t, g - t).
\end{verbatim}\end{minipage}\par\smallskip

The C++ headers (MIT or Apache-2.0) implement the same CPU solver as the Python interface. For the dimensions studied here, \texttt{method="auto"} selects the direct simplex or cell decomposition by active size and dimension. Users can select either or request a multiscale lift without cell sweeps.

\textbf{Interpreting floating-point output.}
The C++ call \texttt{certify<D>(source, target, plan, all\_pairs)} takes the exponent from \texttt{plan.p} and requires both potential vectors of the plan, even without the check of all pairs. It evaluates the problem with the target masses rescaled to the source total, without a balance tolerance of its own; to certify the marginals as supplied, first check that the original totals agree. It measures the geometric objective gap, the largest marginal error relative to total mass and the largest error relative to the requested mass of its own site, after that rescaling. A nonzero residual at an empty site gives infinite local error, and a negative listed shipment gives infinite global marginal error, even if every row and column sum agrees. The full check measures dual violations and the cost of repairing both marginals (Section~\ref{sec:repair}). A partial check skips the pair-dependent tests and reports them as NaN; \texttt{Certificate::optimal()} then judges only the objective gap and the marginals. The rejections shown below use the full check. Solver status \texttt{optimal} records numerical termination; \texttt{stalled} indicates an unresolved numerical solve.

With the true maximum over all pairs in cost units, let $\delta=\max(0,\max_{ij}(f_i+g_j-c_{ij}))$. Subtracting $\delta$ from every $f_i$ gives a feasible dual in exact arithmetic. Thus for a feasible $P$,
\[
 a^\mathsf T f+b^\mathsf T g-M\delta\ \le\ V\ \le\ \cost(P).
\]
Approximate marginal satisfaction alone does not justify the upper bound. Floating-point residuals below are reported as measured quantities.

\textbf{Sensitivity of the value.}
For an optimal plan and $a_i>0$, put $T_i=a_i^{-1}\sum_jP_{ij}y_j$. At differentiability points for squared costs,
$\nabla_{x_i} V=2\sum_jP_{ij}(x_i-y_j)=2a_i(x_i-T_i)$.
At other configurations the same expression $G$, for any optimal $P$, is a Fréchet supergradient of $x\mapsto V$: $V(z)\le V(x)+\langle G,z-x\rangle+\sum_ia_i\|z_i-x_i\|^2$ for all source positions $z$, because $x\mapsto V(x)-\sum_ia_i\|x_i\|^2$ is concave. The PyTorch interface uses the returned arcs to differentiate the cost; the result has these properties when the returned plan is optimal. For already balanced masses an optimal dual pair is a subgradient along balanced variations. When the accepted totals $A,B$ differ beyond roundoff, let $\bar g=b^\mathsf{T}g/B$. The wrapper differentiates the rescaling $b\mapsto(A/B)b$. The resulting mass sensitivities are $f_i+\bar g$ and $(A/B)(g_j-\bar g)$. Sommerfeld and Munk characterize the directional derivative of $W_p^p$ on finite probability spaces using the set of optimal dual potentials~\cite{sommerfeld}.

\subsection{From certificate tolerance to objective error}\label{sec:certscale}
Suppose $P$ is exactly feasible, $C=\cost(P)>0$, $C_{\max}=\max_{ij}c_{ij}>0$, and $D=a^\mathsf{T}f+b^\mathsf{T}g$. If the true objective discrepancy and all-pairs violation satisfy $|C-D|\le\tau C$ and $\delta\le\tau C_{\max}$, the dual shift above gives
\[
 0\le C-V\le C-D+M\delta\le\tau(C+MC_{\max}).
\]
A violation normalized by the largest pair cost alone therefore need not control relative objective error. The full check also tests a repaired dual gap (Section~\ref{sec:repair}). Two supplied permutations illustrate why the distinction matters (Table~\ref{tab:certscale}, Figure~\ref{fig:certscale}). Both use unit masses, squared distances and a full \texttt{certify<2>} check.

\textbf{A distant site and an expensive permutation.}
Put sources at $(0,0),(1,0),(2^{16},0)$ and translate each vertically by $s=2^{-10}$ to obtain the targets. The identity minimizes horizontal transport and costs $V=3s^2$. Swapping the first two targets adds 2. Set $f=(1+s^2,1+s^2,s^2)$ and $g=0$. The dual objective equals the swap cost, but the first two diagonal inequalities each have violation 1. Dividing by $C_{\max}=2^{32}+s^2$ gives $2.33\times10^{-10}$, below $10^{-9}$, although $C/V\simeq699\,052$. The repaired dual gap is $0.99999857$, and the full check rejects the swap.

\textbf{A difference smaller than one rounded arc cost.}
Take the first two sources and translate them vertically by $\ell=2^{28}$ to obtain their targets. The exact identity cost is $2\ell^2$. Each crossed arc has squared length $\ell^2+1$, so swapping the targets adds 2. In binary64, $\ell^2=2^{56}$ is exact and $\ell^2+1$ rounds to it. With $f=(\ell^2,\ell^2)$ and $g=0$, the full check retains a relative residual of $1.38778\times10^{-17}$. It accepts at tolerance $10^{-9}$ and rejects at zero tolerance: the excess is small relative to the objective, although it is not zero.

\begin{table}[htbp]\centering\small
\begin{tabular}{lrcc}\toprule
Supplied swap & Repaired dual gap & Accepted at $10^{-9}$ & Accepted at $0$\\\midrule
Three sites, $s=2^{-10}$ & $0.99999857$ & No & No\\
Two sites, $\ell=2^{28}$ & $1.38778\times10^{-17}$ & Yes & No\\\bottomrule
\end{tabular}
\caption{Full checks on exactly feasible swaps of excess cost 2. Both identity controls pass at both tolerances.}\label{tab:certscale}
\end{table}
\fig{\certscalepic}{Two scales that a full certificate must address. At left the normalized dual violation alone is below the chosen tolerance despite a large relative objective error. At right the exact crossed arc cost is one unit above $2^{56}$, inside its binary64 rounding interval.}{fig:certscale}
The supplement gives the program, \path{reproduction/certificate_scale.cpp}, and its results, \path{reproduction/certificate_scale.csv}.

\subsection{Checking the cost of dual and marginal repairs}\label{sec:repair}
A large cost on an unused arc affects the normalized violation in Section~\ref{sec:certscale}. A sharper lower estimate accounts for the amount of mass exposed to each violated row. Write $D=a^\mathsf{T} f+b^\mathsf{T}g$ and set
\[
 \delta_i=\max(0,\max_j(f_i+g_j-c_{ij})),\qquad
 D_{\rm row}=D-\sum_i a_i\delta_i .
\]
Since $f_i-\delta_i+g_j\le c_{ij}$ on every pair, $D_{\rm row}\le V$. In the three-site swap only the first two source potentials need a unit correction. This lowers $D$ by exactly 2, exposing the full excess despite the distant third site. In the two-site swap the supplied dual already attains $V$. The verifier accumulates residuals before rounding the gap for display, so the two extra units remain visible even when the displayed primal and dual objectives coincide.

When a nonnegative trial plan $P$ has marginal residuals, let $U$ bound the additional cost of restoring feasibility. Trimming surplus mass and filling deficits on the complete graph gives one such bound from the missing mass and an upper bound on unit costs, the cost across the diagonal of the joint bounding box of both clouds. Any such bound gives a repaired coupling of cost at most $C+U$ for $C=\cost(P)$. A feasible correction along an existing forest can give a sharper estimate. In this release the verifier attempts the correction, on its ordinary arithmetic path, only when the complete-graph allowance exceeds $10^{-12}$ relative to the shipped cost, or is positive at zero cost, and uses it only if the listed entries of $P$, zero entries included, form a forest without duplicate pairs that carries the marginals and the cost change can be evaluated. The forest value then replaces the complete-graph allowance, even in the uncommon case where it is the larger; both are valid bounds. Otherwise only the complete-graph bound applies; it can make the sum of the relative repair allowance and the repaired dual gap exceed the tolerance, even for a rounded representation of an optimal plan. For $C>0$, the full check compares the sum of \texttt{feasible\_gap} and \texttt{marginal\_cost\_bound} to the requested tolerance. These terms measure the objective discrepancy from the row-corrected dual and the repair allowance relative to the shipped cost. For a positive cost the repair allowance, in the trigger above and in \texttt{marginal\_cost\_bound}, is divided by the lower end of the uncertainty interval of the evaluated cost, clipped at zero; a positive allowance over a zero divisor is infinite. The full check also tests the raw gap, both marginal errors and the normalized dual violation. Zero primal cost requires zero repair allowance. For general powered distances, unresolved cost-evaluation uncertainty enters the gap.

\textbf{A small mass that must travel far.}
Put sources at $(0,0),(L,0)$ and targets one unit above them, with $L=2^{16}$ and $e=2^{-32}$. Supplies are $(1,1)$ and demands $(1+e,1-e)$. The trial diagonal ships one unit on each arc and costs 2. Prices $f=(1,1)$, $g=(0,0)$ give a feasible dual with the same value. Both marginal errors are below $10^{-9}$. Yet at least $e$ units must travel from the right source to the left target. Each pays $L^2$ extra, so $V=2+eL^2=3$. The full check rejects the trial diagonal on its relative repair allowance of $0.5000000001164$. Moving exactly $e$ units across gives the optimal coupling. With $f=(1-L^2,1)$ and $g=(L^2,0)$ the repaired plan passes at zero tolerance. Figure~\ref{fig:repaircost} shows the change in shipments. The supplement gives the plans in \path{reproduction/marginal_repair.cpp} and their measurements in \path{reproduction/marginal_repair.csv}.
\fig{\repaircostpic}{Each source supplies one unit. The squared vertical distance contributes 2 to either objective. Repairing the trial diagonal adds the horizontal cost $eL^2=1$. Arrow labels are flows. Distances are schematic.}{fig:repaircost}

\FloatBarrier
\section{Point clouds against Bonneel's network simplex}\label{sec:bonneel}
The network simplex of Bonneel et al.~\cite{bonneel}, called the reference below, solves the linear program that \lib{} solves, on a dense bipartite graph with a stored cost for every pair. This section times both solvers on the same planar clouds, with release 1.2.3 of \lib{}.

\textbf{Instances.}
Each cloud has $n$ sites, uniform in $[0,100)^2$, and the costs are squared Euclidean distances. In the \emph{shared} family both measures are supported on the same $n$ sites, as in the example program of Bonneel's repository; in the \emph{distinct} family the two clouds are independent. Each cloud draws independent integer weights between 1 and $2^{20}$ and rescales them to integers that sum to $2^{40}$; the masses are these integers times $2^{-40}$, random and nonuniform. Every partial sum of such masses is a binary64 number, so the two totals are equal exactly and a simplex method computes its flows without rounding. With separately normalized masses, in the series of Section~\ref{sec:threads}, the reference reported \texttt{INFEASIBLE} at four of seven sizes; the records do not establish the cause, and on the masses used here it reported optimal status on every call. There are three instances per family at each of seven sizes from 1\,000 to 100\,000 sites, and each was solved once on one thread and once on sixteen: 84 calls per solver.

\textbf{Protocol.}
Both programs are compiled in the job from source by g++ 14.2 with the compiler flags \mbox{\texttt{-O3 -march=native -fopenmp}}. They build their arrays from the same generator and print a hash of them, which agrees on every instance. The reference is compiled from the two headers of the cited revision of its repository~\cite{bonneel}, unmodified, and is used as in its example program: a full bipartite graph, binary64 supplies and costs, 64-bit arc identifiers, arc mixing, and the squared distance of every pair stored before the solve. The Makefile of that repository compiles the example with \texttt{-Ofast} and further optimization flags; here both programs share the flags above. The timer of the reference covers \texttt{run()} alone. The set-up before it, in which the example program builds the graph and fills the costs, is reported separately (Table~\ref{tab:bonneelmemory}) and enters no ratio; counting it would only raise the ratios. For \lib{} the timer covers the complete \texttt{solve()} call, from the coordinates and masses to the plan; the solver is called through its C++ interface with default options and receives these masses as binary64 values. Each call ran alone in a job that held a whole node with two AMD EPYC 9655 processors and 810\,GB of memory, with \texttt{OMP\_PLACES=cores} and \texttt{OMP\_PROC\_BIND} set to \texttt{close} for sixteen threads and to \texttt{spread} for one. Four nodes of this model shared the queue, so the calls on one instance did not always run on the same node. Each call was made once, under a limit of four hours that none reached.

\textbf{Times.}
All 168 calls reported optimal status, and the four costs reported on an instance agree within $2.1\times10^{-14}$, relatively. \lib{} was the faster solver on every instance at both thread counts (Table~\ref{tab:bonneel}, Figure~\ref{fig:bonneel}), and the ratio of the median times grows with the size. From 1\,000 to 100\,000 sites it goes from 2.8 to 320 on shared sites and from 3.3 to 399 on distinct clouds on one thread, and from 6.6 to 894 and from 7.2 to 1\,164 on sixteen. At 100\,000 sites per cloud on distinct clouds, the simplex phase of the reference took a median of 1\,298\,s on one thread and 770\,s on sixteen, and the complete \lib{} solve 3.25\,s and 0.662\,s. On logarithmic axes, the slope between the one-thread medians at 20\,000 and at 100\,000 sites is 2.38 on shared sites and 2.42 on distinct clouds for the reference, and 1.17 in both families for \lib{}. Sixteen threads shortened the median \lib{} solve at 100\,000 sites by a factor of 4.6 on shared sites and 4.9 on distinct clouds, and the simplex phase of the reference by 1.7 in both; at 1\,000 and 2\,000 sites the reference was slower on sixteen threads than on one in both families.
\begin{table}[htbp]\centering\small
\begin{tabular}{rrrrrrr}\toprule
 & \multicolumn{3}{c}{1 thread} & \multicolumn{3}{c}{16 threads}\\\cmidrule(lr){2-4}\cmidrule(lr){5-7}
Sites & \lib{} (s) & Bonneel (s) & Ratio & \lib{} (s) & Bonneel (s) & Ratio\\\midrule
\multicolumn{7}{@{}l}{\emph{Shared sites}}\\
1\,000 & 0.0139 & 0.0395 & 2.8 & 0.0127 & 0.0839 & 6.6\\
2\,000 & 0.0329 & 0.161 & 4.9 & 0.0326 & 0.226 & 6.9\\
5\,000 & 0.0978 & 0.983 & 10 & 0.0507 & 0.918 & 18\\
10\,000 & 0.213 & 4.49 & 21 & 0.0799 & 3.46 & 43\\
20\,000 & 0.478 & 21.8 & 46 & 0.155 & 17.4 & 113\\
50\,000 & 1.38 & 158 & 115 & 0.313 & 119 & 380\\
100\,000 & 3.15 & 1\,009 & 320 & 0.683 & 610 & 894\\
\addlinespace
\multicolumn{7}{@{}l}{\emph{Distinct clouds}}\\
1\,000 & 0.0136 & 0.0441 & 3.3 & 0.0136 & 0.0983 & 7.2\\
2\,000 & 0.0353 & 0.206 & 5.8 & 0.0356 & 0.299 & 8.4\\
5\,000 & 0.101 & 1.28 & 13 & 0.0558 & 1.19 & 21\\
10\,000 & 0.227 & 5.99 & 26 & 0.0885 & 4.64 & 52\\
20\,000 & 0.493 & 26.6 & 54 & 0.154 & 21.1 & 137\\
50\,000 & 1.50 & 237 & 158 & 0.344 & 187 & 542\\
100\,000 & 3.25 & 1\,298 & 399 & 0.662 & 770 & 1\,164\\
\bottomrule\end{tabular}
\caption{Complete \lib{} solve against the simplex phase of Bonneel's network simplex on the same instances: medians over three instances, and the ratio of the two medians.}\label{tab:bonneel}
\end{table}

\fig{\includegraphics[width=\linewidth]{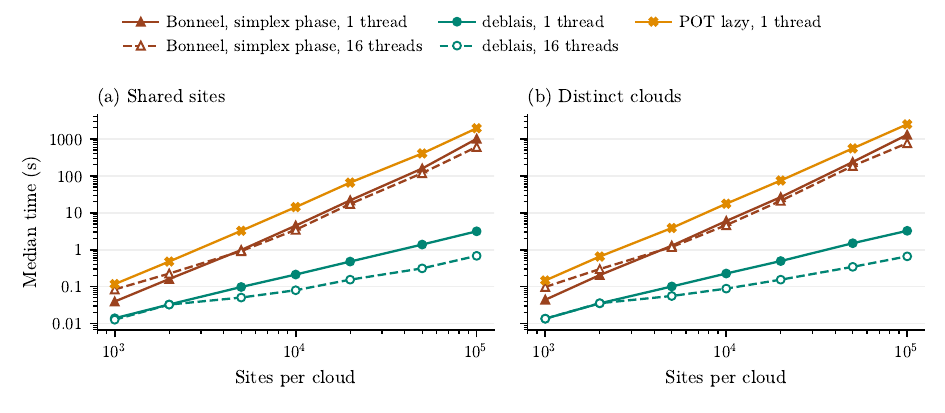}}{Median time over three instances against the number of sites per cloud, for the complete \lib{} solve, for the simplex phase of Bonneel's network simplex and, from the campaign of Section~\ref{sec:pot} on the same instances, for the lazy solver of POT. The range over the three instances is at most a factor of 1.4, about the size of the markers.}{fig:bonneel}

\textbf{Set-up and memory.}
The reference keeps 17 bytes for every pair: a binary64 cost, two 32-bit endpoints and one byte of state. Its process peaked at 170\,GB at 100\,000 sites. The set-up before \texttt{run()} builds the graph and the solver, stores the cost of every pair in a serial loop, as the example program does, and installs the supplies. At 100\,000 sites it took a median of 92.4\,s over the twelve calls, which the times above exclude. The \lib{} process, which holds the coordinates, the masses and the returned plan, peaked at 155\,MB on one thread and 335\,MB on sixteen over both families (Table~\ref{tab:bonneelmemory}), and at 150\,MB and 331\,MB on the distinct clouds, where the reference also peaked at 170\,GB.

The peaks of \lib{} come from a separate pass over the same 42 instances. Linux carries the peak resident memory of a process across \texttt{exec}, so a program never reports less than the program that started it occupied: 15.8\,MB for the Python driver of the timing jobs, which is all that they recorded for \lib{} in 30 of its 84 calls, at up to 5\,000 sites. In the separate pass a launcher written in C starts the same program and reads its peak; where the timing jobs of this section recorded more than their driver occupied, the two measurements of \lib{} differ by at most 17\%. Every peak of the reference exceeds that of its driver and is its own. All these peaks are read from the kernel's count of resident pages, which is approximate on these nodes: Linux~6.12 counts the resident pages of a process per processor and folds these counts into the total, from which it takes the peak, by batches of 384 pages, 1.57\,MB, so that an empty program reads as zero. A second run of each call of the pass also counted the resident pages in the page tables of the process when its solve returned. In 25 of the 84 runs, at up to 20\,000 sites, this count exceeded the peak that the kernel reported for that same run, by up to 2.02\,MB on one thread and 2.84\,MB on sixteen. The smallest peaks of \lib{} are therefore low by a few megabytes: at 1\,000 sites on one thread the largest such count was 6.82\,MB where Table~\ref{tab:bonneelmemory} gives 4.80\,MB.
\begin{table}[htbp]\centering\small
\begin{tabular}{rrrrr}\toprule
 & \multicolumn{2}{c}{Bonneel} & \multicolumn{2}{c}{\lib{} peak (MB)}\\\cmidrule(lr){2-3}\cmidrule(lr){4-5}
Sites & Set-up (s) & Peak (GB) & 1 thread & 16 threads\\\midrule
1\,000 & 0.00572 & 0.0189 & 4.80 & 6.38\\
2\,000 & 0.0219 & 0.0701 & 7.96 & 7.95\\
5\,000 & 0.134 & 0.428 & 13.6 & 25.0\\
10\,000 & 0.536 & 1.70 & 23.0 & 39.1\\
20\,000 & 2.34 & 6.81 & 33.9 & 85.1\\
50\,000 & 15.9 & 42.5 & 81.4 & 210\\
100\,000 & 92.4 & 170 & 155 & 335\\
\bottomrule\end{tabular}
\caption{Set-up time of the reference before its simplex phase (median of its twelve calls at each size) and largest peak resident memory of each process over the calls at each size. The peaks of the reference are in GB, those of \lib{} in MB; the latter come from the separate memory pass on the same instances, and the smallest are low by a few megabytes (see the text).}\label{tab:bonneelmemory}
\end{table}

\textbf{Scope.}
This comparison covers one geometry and one mass regime: sites uniform in a square, squared distances, and random nonuniform masses that balance exactly. It says nothing of equal masses, of other dimensions or exponents, or of clustered clouds, and the times of \lib{} change with the dimension and the mass regime (Section~\ref{sec:clouds}). The ratios set a complete solve against the simplex phase of the reference, each called once per instance and thread count on nodes of one model. Neither the one-thread nor the sixteen-thread ratios should be extrapolated beyond 100\,000 sites: in the shared-site series of Section~\ref{sec:threads}, from 100\,000 to 200\,000 sites the one-thread time of \lib{} grew by a factor of 4 and its sixteen-thread time by a factor of 11, so that the ratio of the two fell from 4.88 to 1.82. Section~\ref{sec:pot} measures the lazy solver of POT, which adapts the reference without its cost table.

\FloatBarrier
\section{Point clouds against the lazy solver of POT}\label{sec:pot}
The dense exact solver of POT adapts the reference of Section~\ref{sec:bonneel}. Since release 0.9.7, POT also has a lazy variant that stores no cost and computes the cost of an arc from the coordinates each time it prices it~\cite{pot,potrelease}. This section times that variant and \lib{} on the 42 instances of Section~\ref{sec:bonneel}.

\textbf{Protocol.}
POT 0.9.7 was installed from the wheel that the Python Package Index distributes, in CPython 3.13.5 with NumPy 2.5.5 and SciPy 1.18.1; the supplement pins the three wheels by hash. A C++ program writes each instance with the generator of Section~\ref{sec:bonneel}, and the Python program that reads it recomputes the hash of the arrays, which is that of the campaign of that section on every instance. The solver is called as \texttt{ot.solve\_sample(x, y, a, b, metric=\textquotesingle{}sqeuclidean\textquotesingle{}, lazy=True, max\_iter=10**15)}, and the timer covers this call alone, without the start of the interpreter, the imports or the reading of the instance. The lazy solver has no thread parameter; it ran on one thread, in a process bound to one core. The limit on the number of pivots was raised because its default, 100\,000, does not suffice here: with the default, on the first instance of each family, the call ended with POT's warning that the limit was reached before optimality at every size from 10\,000 sites, and reported costs from 0.64 to 3.9 times the optimal ones. A cost below the optimum cannot be that of a feasible plan; the plans of these stopped calls were not kept. \lib{} was run again in the same jobs, on one thread and on sixteen, with the program, the compiler and the flags of Section~\ref{sec:bonneel}. Each call ran alone on a whole node with two AMD EPYC 9655 processors and 810\,GB of memory, and was made once, under a limit of twelve hours that none reached; six such nodes shared the queue.

\begin{table}[htbp]\centering\small
\begin{tabular}{rrrrr}\toprule
 & \multicolumn{2}{c}{\lib{} (s)} & \multicolumn{2}{c}{POT lazy, 1 thread}\\\cmidrule(lr){2-3}\cmidrule(lr){4-5}
Sites & 1 thread & 16 threads & Time (s) & Ratio\\\midrule
\multicolumn{5}{@{}l}{\emph{Shared sites}}\\
1\,000 & 0.0140 & 0.0128 & 0.117 & 8.4\\
2\,000 & 0.0325 & 0.0326 & 0.479 & 15\\
5\,000 & 0.0974 & 0.0503 & 3.26 & 33\\
10\,000 & 0.203 & 0.0803 & 14.3 & 70\\
20\,000 & 0.479 & 0.157 & 65.9 & 137\\
50\,000 & 1.37 & 0.310 & 405 & 294\\
100\,000 & 3.16 & 0.677 & 1\,954 & 619\\
\addlinespace
\multicolumn{5}{@{}l}{\emph{Distinct clouds}}\\
1\,000 & 0.0135 & 0.0136 & 0.147 & 11\\
2\,000 & 0.0355 & 0.0352 & 0.653 & 18\\
5\,000 & 0.105 & 0.0515 & 3.87 & 37\\
10\,000 & 0.226 & 0.0905 & 17.6 & 78\\
20\,000 & 0.493 & 0.153 & 75.0 & 152\\
50\,000 & 1.50 & 0.340 & 555 & 370\\
100\,000 & 3.26 & 0.663 & 2\,500 & 766\\
\bottomrule\end{tabular}
\caption{Complete \lib{} solve against the \texttt{solve\_sample} call of the lazy solver of POT, on the instances of Table~\ref{tab:bonneel}: medians over three instances, and the ratio of the two one-thread medians.}\label{tab:pot}
\end{table}

\textbf{Times.}
All 126 calls reported optimal status. On every instance, the three reported costs, the cost recomputed from the plan of POT and the cost of \lib{} recorded in the campaign of Section~\ref{sec:bonneel} agree within $1.9\times10^{-14}$, relatively; every plan of POT reproduces both marginals, has no negative entry and has $2n-1$ stored entries. \lib{} was the faster solver on every instance at both thread counts (Table~\ref{tab:pot}), and the ratio of the one-thread medians grows with the size: from 1\,000 to 100\,000 sites it goes from 8.4 to 619 on shared sites and from 11 to 766 on distinct clouds. At 100\,000 sites per cloud on distinct clouds, the lazy solver took a median of 2\,500\,s, and \lib{} 3.26\,s on one thread and 0.663\,s on sixteen. On logarithmic axes, the slope between the medians of the lazy solver at 20\,000 and at 100\,000 sites is 2.11 on shared sites and 2.18 on distinct clouds. The lazy solver was also slower than the simplex phase of Bonneel's dense program, which is compiled for the node and timed without its set-up: its medians are 1.9 to 3.3 times those of that phase on one thread in Table~\ref{tab:bonneel}, measured on the same instances in the campaign of Section~\ref{sec:bonneel} (Figure~\ref{fig:bonneel}). From 10\,000 sites, the medians of \lib{} in the two campaigns differ by at most 5\%.

\textbf{Memory.}
The lazy solver stores neither a cost nor endpoints for the pairs of sites, but it keeps the state of every pair on two bits: $nm/4$ bytes, 2.50\,GB at 100\,000 sites per cloud. Its release notes give its memory as $O(n+m)$~\cite{potrelease}; the measured peaks follow the count of states (Table~\ref{tab:potmemory}). At 100\,000 sites the POT process peaked at 2.65\,GB, 2.55\,GB above its peak before the call, and the \lib{} process at 155\,MB on one thread. Two bits per pair are 68 times less than the 17 bytes of the dense reference, and still quadratic: $10^6$ sites per cloud would need 250\,GB of states, and $10^8$ sites 2.5 petabytes. Figure~\ref{fig:memory} gathers the peaks of the three programs and continues those of \lib{} with the shared-site series of Section~\ref{sec:threads}, whose calls the launcher of Section~\ref{sec:bonneel} starts: at $10^{8}$ sites per cloud the \lib{} process peaked at 182\,GB on one thread and 193\,GB on sixteen, 1\,821 and 1\,925 bytes per site.
\begin{table}[htbp]\centering\small
\begin{tabular}{rrrrrr}\toprule
 & \multicolumn{3}{c}{POT lazy (MB)} & \multicolumn{2}{c}{\lib{} peak (MB)}\\\cmidrule(lr){2-4}\cmidrule(lr){5-6}
Sites & Before the call & Peak & $n^2/4$ bytes & 1 thread & 16 threads\\\midrule
1\,000 & 96.6 & 96.6 & 0.250 & 4.80 & 6.38\\
2\,000 & 96.6 & 98.2 & 1.00 & 7.96 & 7.95\\
5\,000 & 96.6 & 105 & 6.25 & 13.6 & 25.0\\
10\,000 & 96.5 & 127 & 25.0 & 23.0 & 39.1\\
20\,000 & 98.3 & 207 & 100 & 33.9 & 85.1\\
50\,000 & 99.7 & 748 & 625 & 81.4 & 210\\
100\,000 & 103 & 2\,648 & 2\,500 & 155 & 335\\
\bottomrule\end{tabular}
\caption{Largest peak resident memory of each process over the calls at each size, in MB. For POT, the peak before the call covers the interpreter, the imported packages and the instance, and $n^2/4$ bytes hold two bits for every pair of sites. The peaks of \lib{} are those of Table~\ref{tab:bonneelmemory}.}\label{tab:potmemory}
\end{table}

\fig{\includegraphics[width=\linewidth]{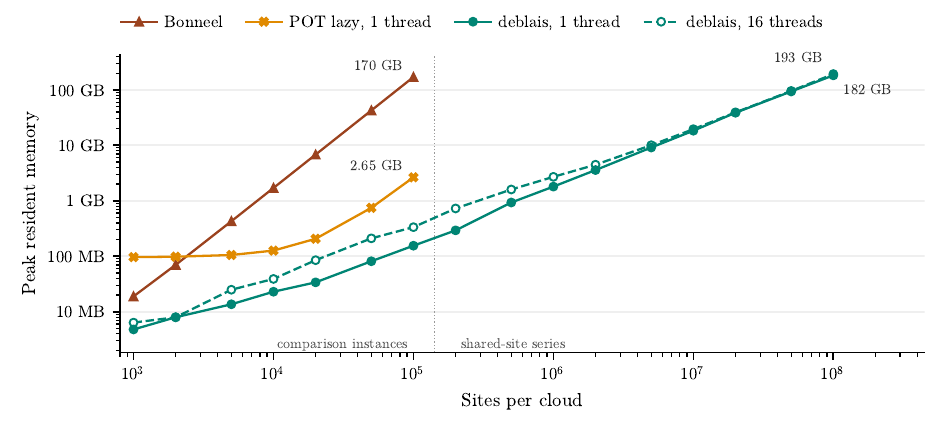}}{Peak resident memory of each process against the number of sites per cloud. Up to 100\,000 sites, on the instances of Sections~\ref{sec:bonneel} and~\ref{sec:pot}: the largest peak over the calls at each size, from the separate memory pass for \lib{}. Beyond, on the shared-site series of Section~\ref{sec:threads}: one call per size and thread count.}{fig:memory}

\textbf{Scope.}
This comparison shares the limits of the previous one: one geometry, one mass regime, and one call per instance on nodes of one model. POT is measured as its users install and call it, from its wheel and through its Python interface, whereas \lib{} is a C++ program compiled in the job for the processor of the node; the timer of POT covers all of \texttt{solve\_sample}. The lazy solver can start from given potentials, an option that was not used. The dense and sparse solvers of POT were not measured.
\FloatBarrier
\section{Cartesian grids: the DOTmark images}\label{sec:dotmark}
DOTmark~\cite{dotmark} supplies ten image classes with ten images each. The 45 unordered pairs in each class give 450 instances at each of five resolutions. We normalize both images to mass one and use squared Euclidean distances on the grid $(i/n,j/n)$, where $n$ is the image side. Zero pixels remain inactive sites.

\textbf{Protocol and coverage.}
The CPU measurements use the published \lib{} 1.2.3 wheel for CPython 3.13 on nodes with two AMD EPYC 9655 processors (96 cores each). Each class ran in one job that held a whole node, together with the other programs of Section~\ref{sec:cpusolvers}; the ten jobs ran on five nodes. A job ran one solve at a time, pinned to one physical core or to sixteen physical cores of one NUMA domain. Each measurement is the first call in a fresh process, so the sixteen-core times include the start of the thread pool. The timer surrounds \texttt{solve\_grid}, after imports and input conversion, and includes return of the sparse plan. Each instance was solved once at each allocation; ratios compare the same image pair on the same node. The data set contains 4\,500 calls (Table~\ref{tab:dot-full}, Figure~\ref{fig:dotmark}). All 450 pairs were measured at both allocations at every resolution. Pairs share images and are not independent replicates.

All recorded calls reported \texttt{optimal}, had zero negative mass and passed two checks: the cost recomputed from the plan equals the reported cost (relative tolerance $10^{-10}$, absolute tolerance $10^{-15}$), and the largest marginal error at a single site is at most $5\times10^{-14}$. Define
\[
 e_1(P)=\max\{\|P\one-a\|_1,\|P^\mathsf{T}\one-b\|_1\}.
\]
The largest measured $e_1$ was $4.99\times10^{-15}$. These checks do not include an independent all-pairs dual audit of every returned plan.
\begin{table}[htbp]\centering\small
\begin{tabular}{rrrrr}\toprule
 & & \multicolumn{2}{c}{Median time (s)} & \\\cmidrule(lr){3-4}
Side & Pairs & 1 core & 16 cores & Speedup\\\midrule
32 & 450 & 0.0137 & 0.0138 & 0.99\\
64 & 450 & 0.0854 & 0.0555 & 1.48\\
128 & 450 & 0.437 & 0.166 & 2.51\\
256 & 450 & 2.50 & 0.673 & 3.57\\
512 & 450 & 15.4 & 3.30 & 4.55\\
\bottomrule\end{tabular}
\caption{DOTmark with \lib{} on dual-socket AMD EPYC 9655 nodes. Times are medians over the listed pairs; speedup is the median of within-pair ratios $t_1/t_{16}$.}\label{tab:dot-full}
\end{table}

\fig{\includegraphics[width=\linewidth]{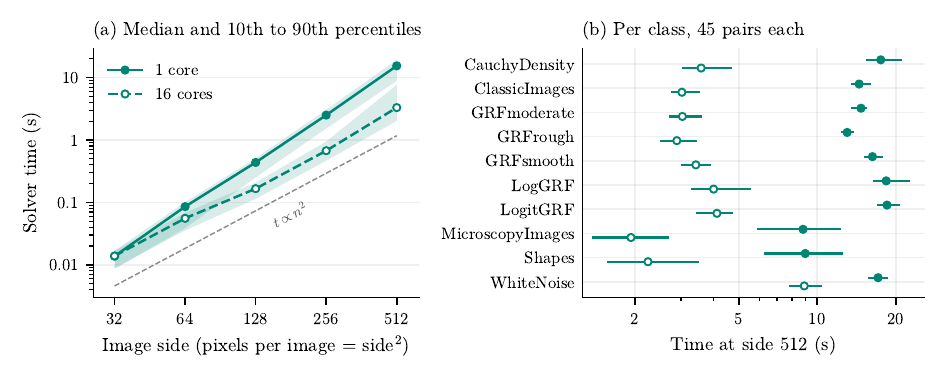}}{DOTmark solve times of \lib{} on dual-socket AMD EPYC 9655 nodes. (a) Medians with 10th to 90th percentile bands over all 450 pairs; the gray dashed line is proportional to the number of pixels $n^2$. (b) Class medians at side 512 on one core (filled circles) and sixteen (open circles), with the same percentile ranges over 45 pairs per class.}{fig:dotmark}
The median paired speedup is 0.99 at side 32 and 4.55 at side 512. Small instances do not amortize the parallel overhead; sixteen available cores do not imply a sixteenfold speedup. The complete solve includes initialization, sequential basis changes and output work as well as parallel searches. The records do not separate those costs. A fixed side length also hides variation in active support and image structure, visible in the class distributions.

\textbf{Memory.}
The records give the peak resident memory of the process of each call, which also holds the Python interpreter, its modules and the two images. Its median is 74, 142 and 477\,MB on one core at sides 128, 256 and 512, and 949\,MB on sixteen cores at side 512. A table of the binary64 costs of all pairs would take 550\,GB at side 512.

\subsection{Other CPU solvers on the same instances}\label{sec:cpusolvers}
Five other programs ran on these instances with the same pinning and allocations: Bonneel's network simplex~\cite{bonneel} on the complete bipartite graph between active pixels; GridOT~\cite{gridot}, which runs a network simplex on the shielding neighborhoods of the grid; MatryoshkaIIO~\cite{iio,matryoshkapaper,matryoshka}, its authors' implementation of the Iterated Inside Out method for DOTmark; the shielding method~\cite{schmitzer} of the R package \texttt{transport}~\cite{rtransport}; and BSP-OT~\cite{bspot}. We call the first three the exact solvers: they solve the unregularized problem on the given masses, Bonneel's solver and GridOT in 64-bit integer arithmetic and MatryoshkaIIO in floating point with a tolerance. Each program had 980 scheduled cases: the 450 pairs at side 32 and pair 1001--1002 of each class at sides 64 to 512, on one core and on sixteen. They ran in the job of their class, on the node of the \lib{} calls: for each pair and side scheduled for all six programs, the job took \lib{} and then each of the five programs in turn, on one core and then on sixteen. A case was skipped when the same pair and allocation returned no plan at a smaller side, or when the program had already timed out on two other classes at the same side and allocation; this second rule depends on the order in which the jobs reached a side: Bonneel's solver was skipped on GRFrough at side 256 on one core but ran on sixteen. Each call had a limit of 3\,600\,s, which covers the Python process that launches the program and checks its plan. Every returned plan was normalized and evaluated by the code that evaluates the plans of \lib{}. We write $C_1$ for the cost of the one-core \lib{} plan of the same pair, so evaluated; $V$ remains the optimal value of~\eqref{eq:lp}.

\textbf{Problems solved.}
Bonneel's solver and GridOT receive the integer DOTmark masses and integer squared distances in grid units. MatryoshkaIIO reads the same integer masses from a text file and writes the positive flows of its plan as text through a local patch. R shielding normalizes each image. When the smallest pixel of either image is below $10^{-9}$ of the total mass, as a zero pixel is, version 0.15-4 adds the shortfall to every pixel of both images. It then rounds the masses to integers of total $10^9$, adjusting the rounding by randomly placed units; our wrapper fixes the seed to 1. R shielding then applies an exact transport method to these perturbed integer marginals. BSP-OT is an approximate method. Our wrapper calls its function \texttt{computeBSPOTCoupling} once, which builds one coupling by a sequential recursion with random pivots and no fixed seed; the merging of several couplings that lowers the cost in~\cite{bspot} is not used.

\textbf{Builds and threads.}
GridOT and MatryoshkaIIO are sequential programs, and R shielding ignores its thread argument, which applies only to another method of the package. For these three programs the two allocations differ only in the cores allowed. Bonneel's solver uses OpenMP. \mbox{BSP-OT} is compiled with OpenMP, and its coupling function recurses sequentially. With g++ 14.2 and \texttt{-DNDEBUG}, GridOT and BSP-OT are compiled at \texttt{-O3 -march=native}, GridOT against LEMON, and Bonneel's solver with the flags of its Makefile, \texttt{-Ofast} among them, and \texttt{-march=native}. MatryoshkaIIO is built by its own Makefile, at \texttt{-O3} without \texttt{-march}. Its instructions prescribe a tolerance \texttt{MYEPS} of $10^{-12}$ instead of the default $10^{-9}$ for the side-512 instances, and side 512 uses a second build with that value. The \lib{} wheel targets \texttt{x86-64-v3} rather than the native instruction set. The references give the revisions.

\textbf{Timers.}
For \lib{} the timer is that of Section~\ref{sec:dotmark}. For the other programs it surrounds the whole child process: its start, reading the images, the solve and writing the plan to a file. The work outside the solve depends on the interface. Our wrapper of Bonneel's solver sets the cost of every arc of the complete bipartite graph and reads the flow of every arc to extract the plan. MatryoshkaIIO reads its text input, written before the timer starts, and writes its plan as text. R starts its interpreter and loads the package. The fastest complete call at side 32 on one core took 3.00\,ms for BSP-OT, 4.94\,ms for GridOT, 14.2\,ms for Bonneel's solver, 16.6\,ms for MatryoshkaIIO and 0.399\,s for R shielding. From side 128, on either allocation, this fastest call is below 1\% of each returned median of each program except BSP-OT, whose solves remain short. The measurements do not separate the solve from the input, set-up and output work, which grows with the size. A control job, run after the campaign on a whole node of the same model, timed each program on a $2\times2$ pair (\path{reproduction/process_start.csv}). On one core, the fastest of its 20 runs took 3.2 to 5.1\,ms for the compiled programs, and starting R and loading \texttt{transport} took at least 0.27\,s. Measured at another time, on another node, these costs give only an order of magnitude of the fixed part of a call. The same job timed 100 interleaved one-core calls each of BSP-OT and GridOT on CauchyDensity 1001--1002 at side 32, with the program, both images and the plan either on the network file system that held the campaign directory, as in the campaign, or copied to a file system in node memory. The median elapsed times were 4.8 and 9.0\,ms for BSP-OT and GridOT with the files on the network file system, against 1.1 and 5.4\,ms in memory, and the 90th percentiles 14.4 and 18.5\,ms against 1.1 and 5.4\,ms. The median CPU times of the calls differ by about 0.1\,ms between the two places, so on this pair the network file system increased the median elapsed time by about 3.7 and 3.6\,ms without a matching increase in CPU time. The campaign did not measure waiting directly. At side 32 on one core, the elapsed time of a call exceeded its CPU time by 12.0 and 7.0\,ms in the median for BSP-OT and GridOT, and by more than 5\,ms on 301 and 235 of their 450 calls. The latency added in the control is 31 and 52\% of these median excesses; the campaign ran on other nodes under other loads, and the measurements do not identify the rest. The CPU time of a campaign call also includes that of the launching process, which can only reduce this excess; in the control it is that of the child process alone.
\begin{table}[tbp]\centering\small
\begin{tabular}{lrrrrrr}\toprule
 & \multicolumn{5}{c}{Median time (s) at side} & Ratio\\\cmidrule(lr){2-6}
Solver & 32 & 64 & 128 & 256 & 512 & at 32\\\midrule
\multicolumn{7}{@{}l}{\itshape One core}\\
\lib{} & 0.0137 & 0.0868 & 0.456 & 2.59 & 16.7 & \\
GridOT & 0.0154 & 0.0645 & 0.675 & 12.2 & 205\rlap{$^\dagger$} & 1.11\\
MatryoshkaIIO & 0.0617 & 0.357 & 3.47 & 34.4 & --- & 4.56\\
Bonneel & 0.101 & 3.10 & 126 & --- & --- & 7.59\\
R shielding & 0.541 & 2.39 & 76.2 & --- & --- & 40.9\\
BSP-OT & 0.0136 & 0.0109 & 0.0173 & 0.0401 & 0.148 & 0.946\\
\addlinespace
\multicolumn{7}{@{}l}{\itshape Sixteen cores}\\
\lib{} & 0.0138 & 0.0590 & 0.176 & 0.696 & 3.67 & \\
GridOT & 0.0167 & 0.0639 & 0.665 & 12.0 & 205\rlap{$^\dagger$} & 1.15\\
MatryoshkaIIO & 0.0619 & 0.356 & 3.47 & 34.5 & --- & 4.52\\
Bonneel & 0.171 & 2.63 & 63.1 & 2\,649\rlap{$^\ast$} & --- & 12.9\\
R shielding & 0.524 & 2.36 & 76.3 & --- & --- & 38.8\\
BSP-OT & 0.0139 & 0.00665 & 0.0122 & 0.0372 & 0.138 & 0.929\\
\bottomrule\end{tabular}
\caption{Median times over the 450 pairs at side 32 and over pair 1001--1002 of each class, ten pairs, at larger sides. The programs scheduled for a pair shared its job and node. The times of the other solvers include process start and input and output; the \lib{} times cover \texttt{solve\_grid} only. The last column is the median over the 450 pairs at side 32 of the time ratio to \lib{} on the same allocation. A dash marks a side where no pair returned. At side 32 the recorded times of BSP-OT and GridOT include time off the CPU; the text gives their CPU times. $^\ast$At side 256 Bonneel's solver returned no plan on one core and a plan only for GRFrough on sixteen cores. $^\dagger$At side 512 GridOT returned no plan for MicroscopyImages on either allocation.}\label{tab:cpusolvers}
\end{table}

\fig{\includegraphics[width=\linewidth]{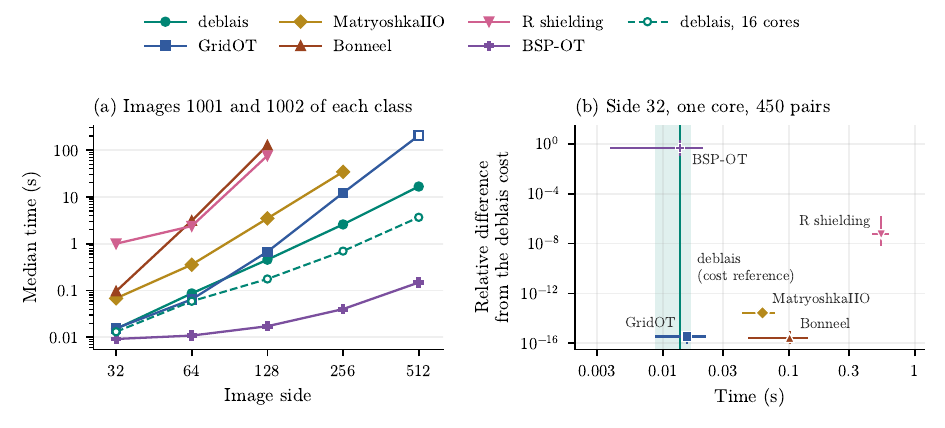}}{The six CPU solvers on the same instances. (a) Median times over pair 1001--1002 of each class, the pairs scheduled at every side, on one core, and for \lib{} also on sixteen cores (dashed). A curve ends at the last side where a pair returned; on the solid curves, an open marker is a median over fewer than ten pairs. The times of the other solvers include process start and input and output. (b) Median absolute relative difference between the cost of a solver and the cost $C_1$ of the one-core \lib{} plan of the same pair, against the median time, with 10th to 90th percentile bars in both directions, over the 450 pairs at side 32 on one core. Differences below $10^{-16}$, including zero, are drawn at $10^{-16}$. \lib{} is the reference of this difference and has no ordinate: the vertical line and the band are the median and the 10th to 90th percentiles of its times.}{fig:cpusolvers}

\textbf{Times.}
Table~\ref{tab:cpusolvers} gives the medians; Figure~\ref{fig:cpusolvers}(a) plots those of the ten pairs scheduled at every side. On one core at side 32, GridOT took 0.0154\,s per pair against 0.0137\,s for \lib{}, and was faster on 199 of the 450 pairs. Its CPU time, which leaves out waiting but includes process start and file input and output, was below that of \lib{} on 425 of them; the median CPU times are 7.0\,ms for GridOT and 13.7\,ms for \lib{}. BSP-OT took 0.0136\,s and was faster on 255; its CPU time was below that of \lib{} on all 450 pairs, with a median of 1.7\,ms. Its median CPU time grows with the side, 1.7, 3.1 and 8.6\,ms at sides 32, 64 and 128, whereas its median recorded time is longer at side 32 than at side 64: at side 32 on one core, the median share of CPU time in the recorded time of a call is 13\% for BSP-OT and 53\% for GridOT. The rest is time off the CPU, part of which the control described under Timers attributes to the network file system. None of the other three programs, MatryoshkaIIO, Bonneel's solver and R shielding, was faster on any pair. At side 64 \lib{} was faster than GridOT on two of the ten pairs. On sixteen cores at side 32, GridOT was faster than \lib{} on 194 pairs and MatryoshkaIIO on none; at side 64 \lib{} was faster than GridOT on five of the ten pairs.

From side 128, the \lib{} call had the shorter recorded time in 58 of the 59 one-core comparisons with a returned plan from an exact solver, and in all 60 on sixteen cores, where GridOT and MatryoshkaIIO remain sequential. The exception is Shapes 1001--1002 at side 128 on one core, 0.336\,s against 0.254\,s for GridOT. At side 256 the one-core medians are 2.59\,s for \lib{} and 12.2\,s for GridOT. On the nine pairs where GridOT returned at side 512 the one-core medians are 17.0\,s for \lib{} and 205\,s for GridOT, and \lib{} took 3.70\,s on the same pairs on sixteen cores. MatryoshkaIIO took 34.4\,s at side 256 and Bonneel's solver 126\,s at side 128. At side 32 Bonneel's solver took 0.171\,s on sixteen cores against 0.101\,s on one; at side 128 it was 2.0 times faster on sixteen. The largest median BSP-OT time is 0.148\,s, and its slowest returned call took 0.192\,s.

Each launched case was timed once, so an individual comparison has no repeated timing. The sequential programs give a measure of the noise: at side 32 the ratio of their sixteen-core to one-core times on the same pair has median 1.00 for GridOT (10th to 90th percentiles 0.49 to 2.05) and 1.01 for MatryoshkaIIO (10th to 90th percentiles 0.82 to 1.22).

\textbf{Costs.}
On every case where they returned, the costs of the three exact solvers agree with $C_1$ to within $8.1\times10^{-14}$, relatively (Table~\ref{tab:cpuquality}). At least one of them returned a plan, on one allocation or both, on 489 of the 490 instances on which they were scheduled, and all three returned on both allocations on 470. This is agreement of evaluated floating-point costs: the records keep no exact integer objective or independent dual bound. The sixteen-core \lib{} costs differ from the one-core costs by at most $1.9\times10^{-14}$, relatively. The R shielding costs differ from $C_1$ by at most $3.3\times10^{-5}$, relatively, and lie below it on 266 of 470 instances, 532 of 940 calls, with $e_1$ up to $2.1\times10^{-5}$. The R shielding plan has the marginals of the perturbed problem, so its cost need not be an upper bound on $V$. The single BSP-OT couplings have $e_1$ up to $3.3\times10^{-11}$. Their median excess over $C_1$ at each side, over the 980 returned couplings, ranges from 26.9 to 45.3\% on one core and from 29.4 to 55.1\% on sixteen. Each case is a single unseeded draw. The largest BSP-OT cost is 5.04 times $C_1$.

\textbf{Failures.}
Each call ran under an address-space limit of 90\% of the memory of its node, 729 or 1\,460\,GB. GridOT stopped with a segmentation fault on MicroscopyImages at side 512 on both allocations after 114\,s. MatryoshkaIIO reported an allocation failure on every class at side 512 on both allocations after 40.6 to 204\,s. Bonneel's solver reached the time limit on CauchyDensity, ClassicImages and GRFmoderate at side 256 on both allocations, and reported an allocation failure on GRFrough at side 512 on sixteen cores after 84.8\,s. R shielding aborted with a glibc heap-consistency error on every class at side 256 on both allocations after 61.0 to 99.6\,s. At side 512 MatryoshkaIIO uses the build with the prescribed tolerance. Separate jobs on four nodes of the same model ran the default build on the same twenty cases; it stopped after 31 to 106\,s with the message ``ERT value too large \dots\ set a smaller Eps.\ value''. In all, the 4\,900 scheduled cases gave 4\,799 returned plans, 43 errors, 21 of them allocation failures under the address-space limit, six timeouts and 52 skipped cases.

These measurements give the elapsed time of each program through the interface and output path described above, in one configuration. They do not compare the algorithms at equal implementation effort, and above side 32 they cover one pair per class.
\begin{table}[htbp]\centering\small
\begin{tabular}{@{}lrrrrrr@{}}\toprule
 & \multicolumn{3}{c}{Cases} & \multicolumn{2}{c}{Relative cost difference} & Largest\\\cmidrule(lr){2-4}\cmidrule(lr){5-6}
Solver & Returned & Failed & Skipped & Smallest & Largest & $e_1(P)$\\\midrule
\lib{}, 16 cores & 2\,250 & 0 & 0 & $-7.57\times10^{-15}$ & $+1.83\times10^{-14}$ & $4.99\times10^{-15}$\\
GridOT & 978 & 2 & 0 & $-1.50\times10^{-14}$ & $+1.60\times10^{-14}$ & $6.94\times10^{-17}$\\
MatryoshkaIIO & 960 & 20 & 0 & $-6.77\times10^{-14}$ & $+8.08\times10^{-14}$ & $1.14\times10^{-13}$\\
Bonneel & 941 & 7 & 32 & $-3.70\times10^{-15}$ & $+3.52\times10^{-15}$ & $1.31\times10^{-16}$\\
R shielding & 940 & 20 & 20 & $-3.25\times10^{-5}$ & $+4.33\times10^{-7}$ & $2.09\times10^{-5}$\\
BSP-OT & 980 & 0 & 0 & $+1.76\times10^{-4}$ & $+4.04\phantom{{}\times10^{-0}}$ & $3.20\times10^{-11}$\\
\bottomrule\end{tabular}
\caption{Outcomes and returned plans, evaluated by the same code. Each of the other solvers had 980 scheduled cases: 450 pairs at side 32 and ten at each larger side, on both allocations. A failed case ended with an error, allocation failures under the address-space limit included, or at the time limit; a skipped case was not started. The relative cost difference is taken from the cost $C_1$ of the one-core \lib{} plan of the same pair. The first row compares the sixteen-core \lib{} plans with the one-core plans on all 2\,250 instances.}\label{tab:cpuquality}
\end{table}

\subsection{CPU and GPU returns on a common image pair}\label{sec:pair}
The GPU comparison uses one image pair, images 1001 and 1002 of WhiteNoise, at all five sides and both CPU allocations. The HALO~\cite{halo,cupdlpx} and HOT~\cite{hot} observations come from a separate campaign on a workstation with an NVIDIA GeForce RTX 5090 and an eight-core Intel i7-9700K, so CPU and GPU times are taken on different machines. GPU elapsed times include return of the coupling. HALO runs with its cuPDLPx backend and default settings, and HOT with tolerance $10^{-6}$. The HOT revision was not recorded with these observations. The calls ran in separate sessions, and each entry below is one observation. The GPU processes had eight CPU threads available. HOT completed at sides 32, 64 and 128 only; each of its couplings is recovered with the dense routine of its authors. These runs stopped after 1\,600, 1\,500 and 1\,100 iterations, with reported KKT residuals between $7.43\times10^{-7}$ and $9.86\times10^{-7}$, below the tolerance. Table~\ref{tab:pair} gives the times and Table~\ref{tab:gpu-quality} the costs of the returned couplings.
\begin{table}[tbp]\centering\small
\begin{tabular}{rrrrr}\toprule
 & \multicolumn{2}{c}{\lib{} (s)} & \multicolumn{2}{c}{GPU (s)}\\\cmidrule(lr){2-3}\cmidrule(lr){4-5}
Side & 1 core & 16 cores & HALO & HOT\\\midrule
32 & 0.00851 & 0.00857 & 0.733 & 1.46\\
64 & 0.0541 & 0.0382 & 1.17 & 1.60\\
128 & 0.265 & 0.119 & 1.87 & 2.52\\
256 & 1.84 & 0.599 & 6.11 & ---\\
512 & 17.6 & 9.51 & 28.0 & ---\\
\bottomrule\end{tabular}
\caption{WhiteNoise 1001--1002: \lib{} on an AMD EPYC 9655 node, HALO and HOT on the RTX 5090. A dash marks a side with no completed HOT observation.}\label{tab:pair}
\end{table}
\begin{table}[tbp]\centering\small
\begin{tabular}{rlrrrr}\toprule
Side & GPU solver & Reported objective & Coupling cost & $e_1(P)$ & $C_{\max}e_1/C_1$\\\midrule
32 & HALO & --- & $+9.82\times10^{-6}$ & $1.22\times10^{-6}$ & 0.00330\\
32 & HOT & $-2.62\times10^{-4}$ & $+4.90\times10^{-3}$ & $1.32\times10^{-5}$ & 0.0357\\
64 & HALO & --- & $-4.17\times10^{-5}$ & $1.55\times10^{-6}$ & 0.0158\\
64 & HOT & $-6.08\times10^{-4}$ & $+5.08\times10^{-1}$ & $4.16\times10^{-4}$ & 4.23\\
128 & HALO & --- & $+2.04\times10^{-3}$ & $1.86\times10^{-6}$ & 0.0682\\
128 & HOT & $-1.84\times10^{-1}$ & $+3.86\phantom{{}\times10^{-0}}$ & $9.91\times10^{-4}$ & 36.4\\
256 & HALO & --- & $+1.84\times10^{-3}$ & $1.57\times10^{-6}$ & 0.191\\
512 & HALO & --- & $+3.16\times10^{-3}$ & $4.83\times10^{-6}$ & 2.22\\
\bottomrule\end{tabular}
\caption{Signed cost differences relative to the matching one-core \lib{} cost $C_1$, on normalized masses: the objective reported by the solver, where one was recorded, and the cost of the returned coupling. The last column is the repair allowance of the bound given in the text, relative to $C_1$.}\label{tab:gpu-quality}
\end{table}

At side 512 HALO returned in 28.0\,s, compared with 17.6\,s for \lib{} on one CPU core and 9.51\,s on sixteen, on different hardware. These are achieved operating points, not timings at equal accuracy. A returned coupling has marginal residuals, so its cost need not be an upper bound on the optimal value $V$: for nonnegative costs, nonnegative plans and unit total mass, trimming excesses, which does not increase a nonnegative cost, and filling the remaining deficits as in~\cite{rounding} gives, with $n$ the image side, the bound
\[
 V\le\cost(P)+C_{\max} e_1(P),\qquad C_{\max}=2(1-1/n)^2.
\]
After trimming, the missing mass is at most $\tfrac12(\|P\one-a\|_1+\|P^\mathsf{T}\one-b\|_1)\le e_1(P)$, and each unit filled costs at most $C_{\max}$. For HALO at side 512 the relative cost difference is~$+3.16\times10^{-3}$, but the allowance $C_{\max}e_1(P)$ of this bound is 2.22 times $C_1$: the difference does not measure accuracy. At side 64 its evaluated coupling cost is $4.17\times10^{-5}$ below $C_1$, relatively, and its measured marginal residual is $e_1=1.55\times10^{-6}$. GridOT, MatryoshkaIIO and Bonneel's solver, which target the unregularized optimum, returned costs within $3\times10^{-14}$ of $C_1$, relatively, on the same instance. If $V$ is within that distance of $C_1$, the HALO cost is below $V$, which no exactly feasible coupling can reach, and the deficit comes from the marginal residual; the records contain no lower bound on $V$ that would establish this. For HOT at side 128 the reported objective has relative difference $-1.84\times10^{-1}$ from $C_1$, and the coupling recovered from its output $+3.86$. Recovery and coupling extraction together occupied 41\% of the 2.52\,s; the records do not show how much of the cost difference arises in the recovery.

An informative lower bound on $V$, for example from feasible dual prices, would bound the repaired plan's suboptimality. The recorded CPU costs supply a comparison value, not such a bound.

\section{Large point clouds: size, dimension and mass regime}\label{sec:clouds}
This section returns to point clouds and takes \lib{} alone to larger sizes, up to $10^8$ sites per cloud, in two to four dimensions and three mass regimes. Source and target sites are independently uniform in the unit cube. For each size, dimension and seed, the same coordinates are used for three regimes, named as in Figure~\ref{fig:clouds} and Tables~\ref{tab:dimensions} and~\ref{tab:exponents}: \emph{equal masses}, the uniform probabilities $1/n$; \emph{integer inputs}, integer weights from 1 to 10 with target weights adjusted to balance supply; and \emph{real masses}, independent weights $0.1+U(0,1)$ normalized on each side. All solves use release 1.2.3 and squared distances, on nodes with two AMD EPYC 9655 processors and 810\,GB of memory. The program is compiled by g++ 14.2 with \texttt{-O3 -march=native -fopenmp} and runs on 192 OpenMP threads with \texttt{OMP\_PLACES=cores} and \texttt{OMP\_PROC\_BIND=spread}; each call ran alone on its node, and each instance was solved once. The timer covers the complete C++ solve and excludes input generation. A call that had not returned after 30 hours was stopped. The shared-site series of Section~\ref{sec:threads} uses other sites and thread counts, given there.

Each size plotted in Figure~\ref{fig:clouds} includes its complete seed set: three seeds through 300\,000 sites, two at one and three million, and one thereafter. The measurements cover dimensions 1--4; here we analyze 2--4, which use the geometric simplex and decomposition. One-dimensional transport has a separate ordered solver and is not included in the dimensional ratios.

\fig{\includegraphics[width=\linewidth]{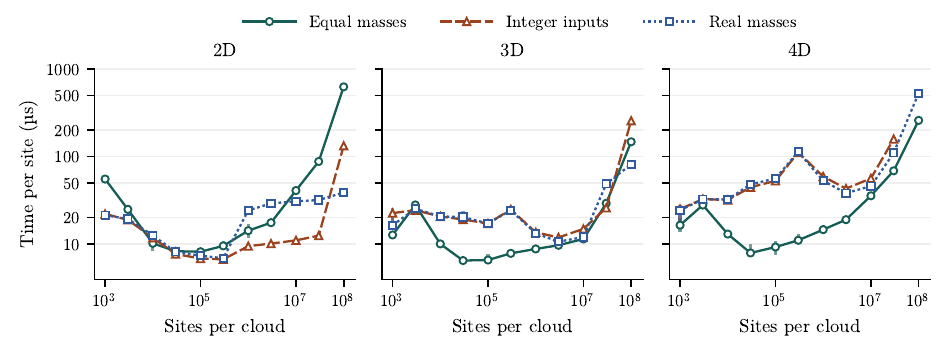}}{Solve time divided by the number of sites per cloud, at 192 allocated threads. Markers are medians; bars, where visible, give the seed range. A flat curve is linear scaling. The 4D integer-input series ends at $3\times10^7$ sites: its solve at $10^8$ was stopped at the limit of 30 hours. A single seed at the largest sizes provides no estimate of timing variability.}{fig:clouds}
\begin{table}[tbp]\centering\small
\begin{tabular}{rlrrr}\toprule
 & & \multicolumn{3}{c}{Median time (s)}\\\cmidrule(lr){3-5}
Sites per cloud & Masses & 2D & 3D & 4D\\\midrule
1\,000\,000 & Equal masses & 14.2 & 8.77 & 14.6\\
 & Integer inputs & 9.44 & 13.6 & 59.2\\
 & Real masses & 24.2 & 13.2 & 52.8\\
\addlinespace
10\,000\,000 & Equal masses & 409 & 114 & 356\\
 & Integer inputs & 110 & 149 & 563\\
 & Real masses & 308 & 120 & 459\\
\addlinespace
100\,000\,000 & Equal masses & 62\,762 & 14\,768 & 25\,933\\
 & Integer inputs & 13\,301 & 25\,670 & $>$30\,h\\
 & Real masses & 3\,877 & 8\,166 & 53\,052\\
\bottomrule\end{tabular}
\caption{Median solve times at selected sizes. Integer inputs use automatic flow selection, which can change arithmetic regime with total mass. The entry $>$30\,h marks a call stopped at that limit.}\label{tab:dimensions}
\end{table}

Table~\ref{tab:dimensions} lists medians at three sizes. The 224 completed independent-cloud solves in dimensions 2--4 reported \texttt{optimal}. At 100 million sites, real masses took 64.6 minutes in 2D, 136.1 minutes in 3D and 14.74 hours in 4D. The longest completed independent-cloud solve is the 2D equal-mass case at 100 million sites, 17.43 hours. The 4D integer-input call at 100 million sites had not returned after 30 hours and was stopped; at 30 million sites that series took 4\,757\,s. The limit applies to the whole process, which also generates its input. The processes of the completed solves in two to four dimensions at 100 million sites, which hold the generated clouds and the returned plan, peaked between 181 and 244\,GB of resident memory. Status \texttt{optimal} is the solver's own report. On the ordinary termination path its final pricing pass finds no eligible arc (Section~\ref{sec:simplex}). A call can also report \texttt{optimal} after a recovery path or after the checks that follow the simplex. The records give the reported status, not the path each run took, and the plans of these large solves were not kept for an independent check.

\subsection{What changes when the dimension rises}\label{sec:dimension}
At one million sites, real-mass medians are 24.21, 13.22 and 52.82\,s in 2D, 3D and 4D. The 4D/3D ratio is 4.00, although each distance has only one additional coordinate. Integer inputs show a ratio of 4.35; equal masses show 1.66. Conversely, the 3D runs were faster than the 2D runs in the equal-mass and real-mass regimes at that size: on these instances elapsed time is not monotone in the dimension. These are medians of two seeds, and the instances differ between dimensions. The internal counters below separate initialization from subsequent work without isolating the cost of each geometric operation.

Several mechanisms may contribute to the cost of additional coordinates beyond the extra arithmetic. Each evaluated squared distance and box bound uses $d$ coordinates. A bounding box can contain much empty space, so its distance lower bound may be weak even when all stored targets are far from the source. When more blocks survive screening, a pricing pass approaches an $O(dnm)$ full search. The hierarchy also depends on grouping sites that remain close in the full cost geometry, while its staggered cells use only the first $\min(d,3)$ coordinates. Coordinates beyond the third affect every transport cost but do not refine that cell partition. These are mechanisms visible in the implementation; the records give pivot counts and initialization times, but no block-visit counts with which to measure pruning efficiency directly.

\textbf{Initialization and final pivots.}
For real masses at one million sites, the median initialization time increases from 8.97\,s in 3D to 35.17\,s in 4D, and the median count of final pivots from about 132\,000 to about 689\,000. In 4D the initialization accounts for about two thirds of the 52.82\,s total. At 100 million sites in 4D, initialization took 10\,205\,s of the 53\,052\,s solve, while the final simplex made 157.6 million pivots. Thus the growth is not confined to computing longer distances: both preparing the support and correcting it become substantial. The single largest run has no repeated timing. Fewer pivots also do not guarantee a shorter solve: the million-site 2D real-mass runs made fewer final pivots than the 3D runs but took longer overall.

\textbf{Beyond the measured dimensions.}
The Hilbert key allocates $\min(21,\lfloor63/d\rfloor)$ bits per coordinate: 15 in 4D, 7 in 8D and only one in 32D. For $32\le d\le63$ the key therefore orders binary orthants by their coordinate bits, without a Hilbert curve. At $d\ge64$, all keys coincide and ties retain input-index order. This removes spatial ordering from the coarse groups and target blocks, although the final cost still uses every coordinate. A C++ instantiation can exceed the Python wheel's default limit of eight dimensions; compilation support is not evidence of efficient high-dimensional transport. The automatic policy selects decomposition from 2\,000 active sites on the larger side in dimension three or more. Comparing it with a forced direct simplex on the same inputs is therefore a useful high-dimensional control. No timing above 4D is reported here.

For Cartesian grids the envelope computations of the separable pricing transform instead take $O(d|X|)$ on two grids of the same shape with $|X|$ sites each (Section~\ref{sec:grid}). Holding $q$ sites per axis gives $|X|=q^d$: linear cost in the number of sites does not remove exponential growth with dimension. Similarly, storing the coordinates of two point clouds requires $O((n+m)d)$ values even when the returned support has only $O(n+m)$ arcs.

\subsection{Empirical size exponents and changes of regime}
A log--log slope describes this finite benchmark range; it is not a complexity guarantee. We fit $\log t=\alpha\log n+\beta$ to the median at each size, with equal weight per size. Table~\ref{tab:exponents} compares the common interval from $10^5$ through $10^7$ sites with the interval from $10^5$ through the largest size at which each series completed.
\begin{table}[tbp]\centering\small
\begin{tabular}{rlrr}\toprule
 & & \multicolumn{2}{c}{Exponent $\alpha$}\\\cmidrule(lr){3-4}
$d$ & Masses & to $10^7$ & full range\\\midrule
2 & Equal masses & 1.33 & 1.58\\
 & Integer inputs & 1.12 & 1.32\\
 & Real masses & 1.38 & 1.26\\
\addlinespace
3 & Equal masses & 1.11 & 1.38\\
 & Integer inputs & 0.91 & 1.26\\
 & Real masses & 0.87 & 1.19\\
\addlinespace
4 & Equal masses & 1.28 & 1.45\\
 & Integer inputs & 0.93 & 1.08\rlap{$^\dagger$}\\
 & Real masses & 0.87 & 1.20\\
\bottomrule\end{tabular}
\caption{Least-squares slopes of log time against log size. Different endpoints, changing seeds and automatic policies limit comparisons between the full-range fits. The full range ends at $10^8$ sites. $^\dagger$This series ends at $3\times10^7$: its solve at $10^8$ was stopped after 30 hours. Counted at that limit, it would raise the fit to at least 1.30, so this exponent understates the growth of the series and is not comparable with the others.}\label{tab:exponents}
\end{table}

A single exponent hides irregular growth. Between consecutive sizes from $10^5$ sites, the local slopes of these nine series range from 0.36 to 2.97, and each fit mixes medians of three, two and one seeds.

The integer-input curves have an explicit policy boundary. At 100 million sites the completed 2D and 3D integer totals are 549\,957\,899 and 550\,022\,583, above the 536\,870\,911-unit perturbation limit (Section~\ref{sec:integer}); the automatic policy then uses real flows. From 30 to 100 million sites, the times of these two series increased by factors of 35.6 and 33.1 while the size increased by a factor of 3.33. This is not a controlled ablation of perturbation, since both size and policy change. Of the six equal-mass and real-mass series, five are steeper on their last step, from 30 to 100 million sites, than on the step before; the local slopes of that last step range from 1.17 to 2.63. The perturbation limit therefore cannot explain every change of slope. The counters establish growth in pivot counts, but do not separate the time per pivot, pricing work, memory traffic and other hardware effects.

\subsection{Thread scaling on shared sites}\label{sec:threads}
A separate series uses identical source and target sites in $[0,100]^2$, drawn with seed zero, and two separately normalized random mass vectors. Each entry is one \lib{} call in a job that held a whole node of the same model, with \texttt{OMP\_PLACES=cores} and \texttt{OMP\_PROC\_BIND} set to \texttt{close} for sixteen threads and \texttt{spread} otherwise (Table~\ref{tab:threads}).
\begin{table}[htbp]\centering\small
\begin{tabular}{rrrr}\toprule
 & \multicolumn{2}{c}{Time (s)} & \\\cmidrule(lr){2-3}
Sites & 1 thread & 16 threads & Ratio\\\midrule
100\,000 & 3.19 & 0.654 & 4.88\\
200\,000 & 12.8 & 7.04 & 1.82\\
500\,000 & 37.0 & 19.4 & 1.91\\
1\,000\,000 & 89.2 & 49.2 & 1.81\\
2\,000\,000 & 177 & 94.5 & 1.88\\
5\,000\,000 & 450 & 215 & 2.10\\
10\,000\,000 & 1\,192 & 640 & 1.86\\
20\,000\,000 & 3\,047 & 1\,563 & 1.95\\
50\,000\,000 & 9\,731 & 4\,127 & 2.36\\
100\,000\,000 & 99\,446 & 15\,274 & 6.51\\
\bottomrule\end{tabular}
\caption{Shared sites, one thread against sixteen, on the same instance at each measured size from 100\,000 sites. At every size the two thread counts ran on different nodes of the same model.}\label{tab:threads}
\end{table}

At 100\,000 sites the observed ratio is 4.88 (the three shared-site instances of Section~\ref{sec:bonneel}, whose masses balance exactly, gave medians of 3.15\,s and 0.683\,s at that size, a ratio of 4.6), and at 50\,000 sites, below the range of Table~\ref{tab:threads}, it is 4.64. At the larger sizes up to 50 million sites it ranges from 1.81 to 2.36: from 100\,000 to 200\,000 sites the sixteen-thread time grew by a factor of 11 and the one-thread time by a factor of 4. The records do not identify the cause of this change. At 100 million sites the ratio is 6.51: the one-thread solve took 27.62 hours, 10.2 times its time at 50 million sites, and the sixteen-thread solve 4.24 hours (Table~\ref{tab:threads}). These single observations do not establish parallel efficiency across geometries. In particular, the times of the 192-thread independent-cloud campaign cannot be set against the shared-site times to infer a thread speedup: coordinates, geometry and mass realizations differ.

\textbf{Bonneel's solver on these masses.}
Bonneel's network simplex was also run on these instances up to 100\,000 sites, with arc mixing and its timer on \texttt{run()}. These calls did not use the program and driver of Section~\ref{sec:bonneel} but \path{reproduction/clouds/reference/bench.cpp}, whose executable was built before the campaign by a command that was not recorded. The reference reported optimal status at 1\,000, 5\,000 and 20\,000 sites, where its costs at both thread counts agree with those of \lib{} within $1.18\times10^{-12}$ in absolute units, and \texttt{INFEASIBLE} at both thread counts at 2\,000, 10\,000, 50\,000 and 100\,000 sites. Exact unit totals admit the feasible coupling $P_{ij}=a_ib_j$, but independent binary64 normalization can leave unequal totals. The reference tests residual artificial flow against zero, while \lib{} can rescale the target marginal. The records do not establish the cause of those statuses; with the exactly balanced masses of Section~\ref{sec:bonneel} the reference reported optimal status at every size.

\FloatBarrier
\section{Implementation and reproducibility}\label{sec:reproducibility}
Paths in Table~\ref{tab:code} are relative to \path{include/deblais/}. The software described is release 1.2.3 (\texttt{a7afa60}), available from the \href{https://github.com/keckj/deblais}{library repository} and the Python Package Index under the MIT or Apache-2.0 license; the comparisons of Sections~\ref{sec:bonneel} and~\ref{sec:pot}, the DOTmark CPU timings, the point-cloud timings of Section~\ref{sec:clouds} and the certificate controls use it. Bonneel's solver and its LEMON ancestry~\cite{lemonflow} informed this C++ implementation.

\begin{table}[htbp]\centering\small
\begin{tabularx}{.98\linewidth}{@{}lX@{}}\toprule
Source file & Operation\\\midrule
\path{solve.hpp} & Balancing, flow units and integer recovery, orientation, centering, race, empty-site duals and output restoration\\
\path{matrix.hpp}, \path{custom_cost.hpp} & Explicit routes and matrix-free pricing\\
\path{detail/curve.hpp} & Spatial ordering for aggregation and pricing\\
\path{detail/pool_simplex.hpp} & Basis, pool pivots, internal prices and artificial flows\\
\path{detail/pricing.hpp} & Geometric bounds and global candidate search\\
\path{detail/multiscale.hpp} & Lifting, cell sweeps and forest extraction\\
\path{detail/auction.hpp} & Bidder candidates, price reuse and auction phases\\
\path{detail/grid.hpp} & Grid detection and separable lower envelopes\\
\path{certificate.hpp} & Plan residuals, objectives and numerical dual checks\\
\path{detail/certificate_blocks.hpp} & Block search for the full dual check\\
\path{detail/forest_marginals.hpp} & Marginal repair along the support forest\\\bottomrule
\end{tabularx}
\caption{C++ source files and the operations they implement.}\label{tab:code}
\end{table}

The companion supplement is posted with this preprint as its ancillary files; it contains the records, benchmark drivers and certificate controls, and the paths \path{reproduction/...} in this paper are relative to its directory \path{reports/deblais/}. The DOTmark CPU measurements of \lib{} are in \path{reproduction/dotmark_cpu.jsonl}. Those of the other CPU solvers, including every error, timeout and skip, are in \path{reproduction/dotmark_solvers.jsonl}, and the start-up control is in \path{reproduction/process_start.csv}. The GPU observations are in \path{reproduction/dotmark_gpu.csv}. The records of the comparison with Bonneel's network simplex (Section~\ref{sec:bonneel}) are in \path{reproduction/bonneel/measurements.jsonl}, next to the two programs and their driver, and those of its separate memory pass in \path{reproduction/memory/measurements.jsonl}, next to its launcher and driver; those of the comparison with the lazy solver of POT (Section~\ref{sec:pot}) are in \path{reproduction/pot/measurements.jsonl}, next to its programs, its driver, the pinned requirements and the records of the calls with the default limit; and those of the point clouds of Section~\ref{sec:clouds} are in \path{reproduction/clouds/measurements.jsonl}. Each record of these four files gives the source revision, a benchmark identifier, node, allocation and compiler version. The DOTmark CPU records give the processor model, node, pinned cores and thread count.

Host names are shortened to labels of the form \texttt{node-cNN} or \texttt{node-fNN}: the cluster name is removed and the node index kept, one label per physical node. The machine logs of the DOTmark jobs, which the snapshot script \path{reproduction/snapshot_dotmark.py} reads and the supplement omits because they name the hosts, recorded the SHA-256 of the 1.2.3 wheel and the result of comparing each member of the wheel under \texttt{deblais/} byte for byte with its installed counterpart. The snapshot script accepts a log only if at least one member was compared, all matched, and the digest equals the one that the Python Package Index lists for that file, which \path{reproduction/snapshot.json} records; it requires an accepted log for the node of every result. Result records identify the execution node, and the driver checks the version that it imports before each call.

The campaign drivers, the affinity policy, and the build script and wrappers of the other solvers are in \path{reproduction/dotmark-cpu}. The script \path{reproduction/performance.py} validates all the records above and regenerates the tables and figures. Timed solves exclude independent validation; the independent-cloud records give costs and solver status without retaining plans for a full certificate. The small certificate controls are supplied independently of the solver.

\section{How other sparse solvers choose arcs}\label{sec:related}
Schmitzer's shielding neighborhoods use the geometry of a current coupling to certify optimality from a sparse set of inequalities~\cite{schmitzer}. GridOT implements and refines this approach on regular grids~\cite{gridot}. GenCol searches among modifications of active configurations and updates a restricted linear program. For two marginals and an edge budget $\beta(n+m)$ with $\beta\ge2$, Friesecke and Penka prove that, from a feasible initial set, it reaches an exact solution with probability one~\cite{gencol}. Iterated Inside Out is an exact primal method for the transportation problem. From a basic feasible solution, it raises several nonbasic variables with negative reduced cost, which typically leaves a feasible point that is not a vertex, and then sets variables to zero until it reaches an improved basic solution~\cite{iio}. MatryoshkaIIO applies a variant of it to DOTmark images~\cite{matryoshkapaper,matryoshka}. The R package \texttt{transport}~\cite{rtransport} provides, among other solvers, Bonneel's network simplex, the shortlist method~\cite{shortlist} and Schmitzer's shielding~\cite{schmitzer}. POT's lazy solver~\cite{potrelease} also computes costs from the coordinates instead of storing them. In release 0.9.7 it keeps the pricing of Bonneel's solver, a cyclic block search over all pairs that computes the cost of each pair it prices, and a state for every pair; Section~\ref{sec:pot} measures it. In \lib{}, the box test in~\eqref{eq:box} excludes all targets in a block using a lower bound on their reduced costs at the current prices. After a pivot those prices can change.

BSP-OT merges couplings obtained from several matched binary space partitions into a sparse plan of lower cost~\cite{bspot}. SER-OT pools edges from tree-generated matchings and solves an assignment on the union~\cite{serot}. HELLO selects large dual violations in both rows and columns to expand a restricted problem~\cite{hello}. These approaches differ in how they propose support and how they test the omitted arcs.

Entropic transport adds an entropy term and computes a coupling by matrix scaling~\cite{cuturi}. At finite regularization, both its objective and its optimizer can differ from those of~\eqref{eq:lp}. A debiased Sinkhorn divergence also subtracts self-transport terms~\cite{feydy}. A timing for a scalar divergence therefore measures a different output from the sparse, unregularized coupling studied here.

\par\ifdim\dimexpr\pagegoal-\pagetotal\relax<8\baselineskip\pagebreak\fi
\section{Discussion}\label{sec:discussion}
The sparse plan identifies the pairs that exchange mass. When it is optimal, it gives position derivatives for squared costs at differentiability points and a supergradient elsewhere. The dual prices identify potentially useful omitted arcs and support an objective check when corrected for their violations. \lib{} combines these roles with geometric initialization, local transport and global pricing.

The measurements illustrate three kinds of scaling, without isolating them. Larger clouds increase support discovery and pivoting work; additional coordinates increase cost evaluation and can weaken spatial grouping; additional threads accelerate only the parallel parts of a solve. The 2D--4D independent-cloud series reaches very large problems, but does not establish a dimension-independent complexity or predict performance on separated shapes. The comparison with Bonneel's network simplex covers only sites drawn uniformly in a square, with random nonuniform masses that balance exactly, three instances per family and size and one call at each thread count, on nodes of one model; it times only the simplex phase of that solver (Section~\ref{sec:bonneel}). The comparison with the lazy solver of POT uses the same instances; its timer covers a call through the Python interface of POT, on one thread, and the dense and sparse solvers of POT were not measured (Section~\ref{sec:pot}). DOTmark results on all 2\,250 instances support paired comparisons of one and sixteen cores across the ten classes. The comparison with other CPU programs covers every pair only at side 32 and one pair per class above it. Its timers include each program's interface, and each launched case was timed once. The GPU observations come from another machine and one image pair. Peak resident memory was recorded for the comparisons with Bonneel's solver and with POT (Sections~\ref{sec:bonneel} and~\ref{sec:pot}), for the DOTmark CPU calls (Section~\ref{sec:dotmark}) and for the point clouds of Section~\ref{sec:clouds}, but not for the GPU observations. Measurements above four dimensions would test whether the cost of additional coordinates keeps growing as in Section~\ref{sec:dimension}; clustered or separated clouds would test the decomposition away from uniform sampling; and controlled thread sweeps would measure which part of a solve is parallel.

In short, a network simplex can solve unregularized transport between point clouds without a cost table. On the planar instances of Section~\ref{sec:bonneel}, \lib{} was faster than the simplex phase of Bonneel's solver at every size from 1\,000 to 100\,000 sites; on distinct clouds of 100\,000 sites that phase took 399 times as long on one thread, and the process of that solver peaked at 170\,GB against at most 332\,MB for \lib{}. The lazy solver of POT drops the cost table but keeps two bits of state for every pair and prices every pair; on these clouds it took 766 times as long as \lib{} on one thread. With storage linear in the number of sites, the size within reach is set by time: independent planar clouds of $10^8$ sites each took 64.6 minutes to 17.4 hours on one node with 192 threads, depending on the masses. \lib{} is not the fastest program on every instance: GridOT was often faster on grids below side 128, and the approximate BSP-OT had the lowest median times from side 64. The times of \lib{} depend on the dimension, the mass regime and the thread count in ways that these measurements record without explaining, and the error of a returned plan is bounded afterward by the verifier, not by the stopping rule.

\textbf{Acknowledgments.} Most of the computations presented in this paper were performed using the GRICAD infrastructure (\url{https://gricad.univ-grenoble-alpes.fr}), which is supported by Grenoble research communities.

\end{document}